\documentclass[12pt]{amsart}
\usepackage{amsmath,bbm, color, esint}
\usepackage{latexsym,mathrsfs,bm}
\usepackage{amsthm,amsfonts,amssymb,amsmath}
\usepackage[english]{babel}
\usepackage{cancel}
\usepackage{hyperref}
\usepackage[latin1]{inputenc}
\usepackage{mathtools}
\usepackage{paralist}
\usepackage{url}
\usepackage{xcolor}

\newcommand{\lr}[1]{\left(#1\right)}

\newcommand{\sumstar}{\sideset{}{^*}\sum}

\newcommand{\summinus}{\sideset{}{^-}\sum}

\newcommand{\sumh}{\sideset{}{^h}\sum}
\newcommand{\sumd}{\sideset{}{^d}\sum}

\renewcommand{\mod}[1]{~\pr{\textnormal{mod}~#1}}
\newtheorem{thm}{Theorem}[section]
\newtheorem{cor}[thm]{Corollary}

\newtheorem{prop}[thm]{Proposition}
\newtheorem{lem}[thm]{Lemma}

\theoremstyle{remark}
\newtheorem{rem}{Remark}

\newtheorem{rem*}{Remark}
\newcommand{\pr}[1]{\left( #1\right)}

\def\sumstar{\operatornamewithlimits{\sum\nolimits^*}}

\newcommand{\sumtwo}{\operatorname*{\sum\sum}}

\newcommand{\comment}[1]{}

\let\originalleft\left
\let\originalright\right
\renewcommand{\left}{\mathopen{}\mathclose\bgroup\originalleft}
\renewcommand{\right}{\aftergroup\egroup\originalright}

\numberwithin{equation}{section}

\begin{document}

\title{Nonvanishing of the family of $\Gamma_1(q)$-automorphic $L$-functions at $s=1/2$}

\author{Zijie Zhou}

\begin{abstract}{We show that at least $\frac{1}{2}$ of the $L$-functions associated to the basis of holomorphic modular forms of fixed weight $k$ with respect to $\Gamma_1(q)$ do not vanish at the central value, as $q\to\infty$ along the primes. This improves previous best known proportion of $\frac{1}{3}$} from the work of Djankovi\'c \cite{D}.

\end{abstract}

\maketitle

\begin{section}{Introduction}

It is widely believed that $L(\frac{1}{2},\chi)\neq 0$, for any primitive Dirichlet character $\chi$. Chowla \cite{C} first conjectured this for primitive real characters. Balasubramanian and Murty \cite{BM} were the first to prove that a small positive proportion of Dirichlet $L$-functions in the family of primitive characters do not vanish at $s=\frac{1}{2}$ for sufficiently large prime modulus $q$. Iwaniec and Sarnak \cite{IS} improved the proportion to $\frac{1}{3}$ for all sufficiently large $q$. For other improvements on the proportion, here we provide a short list of related works \cite{B}\cite{KN}\cite{MV}.

There are many investigations on the nonvanishing at the central value for other families of $L$-functions. In this paper, we consider the $L$-functions associated to the family of $\Gamma_1(q)$-automorphic forms. Before stating our main result, we provide some notation and recall some standard facts.

Let
\begin{align*}
    \Gamma_0(q) = \Big\{ \gamma\in\mathrm{SL}_2(\mathbb{Z}): \gamma\equiv \begin{pmatrix}
        * & * \\
        0 & *
    \end{pmatrix}
    \mod{q}\Big\},
\end{align*}
we denote $S_k(\Gamma_0(q),\chi)$ to be the space of cusp forms of weight $k$, level $q$, and the nebentypus character $\chi$, where $\chi$ is a Dirichlet character of modulus $q$. For congruence subgroups
\begin{align*}
    \Gamma_1(q) = \Big\{ \gamma\in\mathrm{SL}_2(\mathbb{Z}): \gamma\equiv \begin{pmatrix}
        1 & * \\
        0 & 1
    \end{pmatrix}
    \mod{q}\Big\}  \triangleleft \Gamma_0(q),
\end{align*}
we denote $S_k(\Gamma_1(q))$ to be the space of cusp forms of weight $k$ for $\Gamma_1(q)$ (we refer the reader to \cite[Chapter $2$]{I} for basic definitions). Moreover, the space $S_k(\Gamma_1(q))$ is equipped with the Petersson inner product
\begin{align*}
\langle{f,g}\rangle = \int_{\Gamma_1(q)\setminus \mathbb{H}} f(z)\overline{g}(z)y^{k-2} \; dxdy,
\end{align*}
and it has the following decomposition
\begin{align*}
    S_{k}(\Gamma_1(q)) = \bigoplus_{\substack{\chi\mod{q} \\ \chi(-1) = (-1)^k}} S_k(\Gamma_0(q),\chi).
\end{align*}

Let $f\in \mathcal{H}_{\chi}$ be a Hecke eigenform, where $\mathcal{H}_{\chi}$ is an orthonormal basis of $S_k(\Gamma_0(q),\chi)$. It has a Fourier expansion
\begin{align*}
    f(z) = \sum_{n\geq 1} \lambda_f(n) n^{\frac{k-1}{2}} e(nz)
\end{align*}
with the normalized coefficients satisfying the Deligne's bound $|\lambda_f(n)|\leq \tau(n)$ and we denote $e(z) = e^{2\pi iz}$. The $L$-function associated with $f$ is given by
\begin{align*}
    L(s,f) := \sum_{n\geq 1} \frac{\lambda_f(n)}{n^s} = \prod_{p} \lr{1-\frac{\lambda_f(p)}{p^{s}}+ \frac{\chi(p)}{p^{2s}}}^{-1}
\end{align*}
for $\mathrm{Re}(s)>1$. We define the completed $L$-function as
\begin{align*}
    \Lambda(s,f) = \lr{\frac{\sqrt{q}}{2\pi}}^s \Gamma\lr{s+\frac{k-1}{2}} L(s,f),
\end{align*}
which satisfies the functional equation
\begin{align*}
    \Lambda(s,f) = i^{k} \overline{\eta}_f \Lambda(1-s, \overline{f}),
\end{align*}
where $|\eta_f|=1$ is the eigenvalue of the Fricke involution.

For prime level $q$ and odd weight $k\geq 5$, all Dirichlet characters $\chi$ are primitive and $\mathcal{H}_{\chi}$ consists of primitive forms. Then we define the harmonic average of $\alpha_f$ over $\mathcal{H}_{\chi}$ to be
\begin{align*}
    \sumh_{f\in\mathcal{H}_{\chi}} \alpha_f = \frac{\Gamma(k-1)}{(4\pi)^{k-1}} \sum_{f\in \mathcal{H}_{\chi}} \frac{\alpha_f}{||f||^2}.
\end{align*}
Throughout the paper, we use the common convention in analytic number theory that $\epsilon$ denotes an arbitrarily small positive quantity that may vary from line to line. Now we are ready to state the main result:
\begin{thm} \label{thm:main}
        Let $k\geq 5$ be odd. Then we have
    \begin{align*}
        \frac{1}{\varphi(q)} \sum_{\substack{\chi \mod{q} \\ \chi(-1)=(-1)^k}} \; \sumh_{\substack{f\in \mathcal{H}_{\chi} \\ L(\frac{1}{2},f)\neq 0}} 1 \geq \frac{1}{2} -\epsilon
    \end{align*}
     as $q\to\infty$ through primes.
\end{thm}
\begin{rem}
    As Djankovi\'c mentioned in \cite{D}, we can remove the harmonic average through a standard technique (see \cite{IS}\cite{KM}). For the sake of convenience, we choose odd $k$ and prime $q$ to avoid complications with oldforms.
\end{rem}
\end{section}

\begin{section}{The work of Djankovi\'c}
In this section, we briefly review the work \cite{D} to set the stage for our further discussion. Let $f\in S_k(\Gamma_0(q),\chi)$ be a Hecke eigenform, it has the mollifier 
\begin{align} \label{eqn:mollifier}
    M(f) = \sumtwo_{\substack{m,l \\ ml^2\leq M}} \frac{\mu(m)\mu^2(ml)\lambda_f(m)\chi(l)}{\sqrt{m}\;l} \psi(ml^2)
\end{align}
with $M = q^{\Delta}, 0<\Delta<1$ and $\psi$ is a smooth function. Let $P(x) = \sum_{k} a_kx^k$ be a polynomial with $P(0)=0$, we then choose $\psi$ to be the form of
\begin{align*}
\psi(x) = P\lr{\frac{\log M/x}{\log M}}.
\end{align*}
For the given polynomial $P(x)$, we also define the auxiliary function
\begin{align*}
    \widehat{P_M}(s) = \sum_{k} \frac{k!a_k}{s^k (\log M)^k}
\end{align*}
such that
\begin{align} \label{eqn:contourformollifier}
\delta(m<M) P\lr{\frac{\log M/m}{\log M}} = \frac{1}{2\pi i} \int_{(3)} \frac{M^s}{m^s} \widehat{P_M}(s) \frac{ds}{s}.
\end{align}
Next we want to study the first and second mollified moments:
\begin{align*}
    \mathcal{L}(\psi) & := \frac{2}{\varphi(q)} \summinus_{\chi} \sumh_{f\in\mathcal{H}_{\chi}} M(f)L(1/2,f), \\
    \mathcal{Q}(\psi) & := \frac{2}{\varphi(q)} \summinus_{\chi} \sumh_{f\in\mathcal{H}_{\chi}} \Big| M(f)L(1/2,f) \Big|^2,
\end{align*}
where $\summinus_{\chi}$ denotes the summation over odd characters $\chi\mod{q}$ for which $\chi(-1)=(-1)^k = -1$. By the standard procedure \cite[Theorem 5.3]{IK}, we can represent $L(1/2,f)$ as a Dirichlet polynomial of length $\sqrt{q}$:
\begin{align} \label{eqn:FEforfirstmoment}
    L(1/2,f) = \sum_{n\geq 1} \frac{\lambda_f(n)}{\sqrt{n}} U\lr{\frac{2\pi n}{\sqrt{q}}} + i^k\overline{\eta}_f \sum_{n\geq 1} \frac{\overline{\lambda_f}(n)}{\sqrt{n}} U\lr{\frac{2\pi n}{\sqrt{q}}},
\end{align} 
where
\begin{align*}
    U(y) = \frac{1}{2\pi i} \int_{(2)} y^{-s} \frac{\Gamma(\frac{k}{2}+s)}{\Gamma(\frac{k}{2})} G(s)\; \frac{ds}{s}.
\end{align*}
Here, we can choose $G(s)$ to be a polynomial that vanishes at all the poles of $\Gamma(s+\frac{k}{2})$ in the strip $|\mathrm{Re}(s)|\leq A$, for any $A>0$. We also let $G(-s) = G(s)$ and $G(0)=1$. Similarly, we can represent $|L(1/2,f)|^2$ with the smooth sums
\begin{align} \label{eqn:FEforsecondmoment} 
 |L(1/2,f)|^2 = 2\sum_{n_1\geq 1} \sum_{n_2\geq 1} \frac{\lambda_f(n_1)\overline{\lambda_f}(n_2)}{\sqrt{n_1n_2}} V\lr{\frac{4\pi^2n_1n_2}{q}}
\end{align}
with
\begin{align} \label{eqn:V}
V(y) = \frac{1}{2\pi i} \int_{(2)} y^{-s} \frac{\Gamma^2(\frac{k}{2}+s)}{\Gamma^2(\frac{k}{2})} G^2(s)\; \frac{ds}{s}.
\end{align}
One can move the contour of integration accordingly and use Stirling's formula to get the asymptotic bounds for both $U(y)$ and $V(y)$:
\begin{align} \label{eqn:boundforsmoothcutoff}
    U(y), V(y) & = 1 + O(y^A), \quad y\to 0, \\
    U(y), V(y) & \ll y^{-A}, \quad y\gg 1. \notag
\end{align}
After substituting $(\ref{eqn:mollifier}), (\ref{eqn:FEforfirstmoment})$, and $(\ref{eqn:FEforsecondmoment})$ into the mollified moments, we use the following summation formulas to separate the diagonal and off-diagonal terms.
\begin{lem} \label{lem:orthogonalityandPetersson}
The orthogonality relation for Dirichlet characters is
\begin{align*}
\frac{2}{\varphi(q)} \sum_{\substack{\chi\mod{q} \\ \chi(-1)=(-1)^k}} \chi(m)\overline{\chi}(n) = 
\begin{cases}
1 & \quad \text{if $m\equiv n\mod{q}, (mn,q)=1$}, \\
(-1)^k & \quad \text{if $m\equiv -n\mod{q}, (mn,q)=1$}, \\
0 & \quad\text{otherwise}.
\end{cases}
\end{align*}
Petersson's formula gives
\begin{align*}
    \sumh_{f\in\mathcal{H}_{\chi}} \overline{\lambda_f}(m)\lambda_f(n) = \delta(m=n) + \sigma_{\chi}(m,n),
\end{align*}
where
\begin{align*}
    \sigma_{\chi}(m,n) & = 2\pi i^{-k} \sum_{c\equiv0\mod{q}} c^{-1} S_{\chi}(m,n;c) J_{k-1}\lr{\frac{4\pi\sqrt{mn}}{c}} \\
    & = 2\pi i^{-k} \sum_{c=1}^{\infty} (cq)^{-1} S_{\chi}(m,n;cq) J_{k-1}\lr{\frac{4\pi\sqrt{mn}}{cq}}
\end{align*}
and $S_{\chi}$ is the Kloosterman sum defined by
\begin{align*}
    S_{\chi}(m,n;cq) = \sum_{a\overline{a}\equiv 1\mod{cq}} \chi(a)e\lr{\frac{am+\overline{a}n}{cq}}.
\end{align*}
\end{lem}
The orthogonality relation for Dirichlet characters is a standard exercise so we omit its proof here. We refer the reader to \cite[Proposition 14.5]{IK} for more details about Petersson's formula. After applying Lemma \ref{lem:orthogonalityandPetersson}, Djankovi\'c computed the asymptotics for both mollified moments.
\begin{align*}
    \mathcal{L}(\psi) = \mathcal{L}_{\text{main}}(\psi) + O\Big(M^{\frac{3}{2}}q^{-\frac{5}{4}+\epsilon}\Big) \quad\text{and}\quad
    \mathcal{Q}(\psi) = \mathcal{Q}_{\text{main}}(\psi) + O\lr{M^3q^{-\frac{3}{2}+\epsilon}}.
\end{align*}
In the end, the main terms of the mollified moments yield a nonvanishing proportion of
\begin{align} \label{eqn:NonvanishingProportion}
     \frac{1}{\varphi(q)} \sum_{\substack{\chi \mod{q} \\ \chi(-1)=(-1)^k}} \; \sumh_{\substack{f\in \mathcal{H}_{\chi} \\ L(1/2,f)\neq 0}} 1> \frac{1}{1+\Delta^{-1}},
\end{align}
by taking $P(x)=x$ in \cite[section 5.2]{D}. Since the error term in $\mathcal{Q}(\psi)$ restricts the mollifier length to at most $\Delta=\frac{1}{2}$, the nonvanishing proportion becomes $\frac{1}{3}-\epsilon$ as $q\to\infty$. It is easy to see that a larger $\Delta$ will yield a better proportion. In fact, we can improve the error terms for both mollified moments.
\begin{prop} \label{prop:ErrorTermFrom1stMollifiedMoment}
With the notation above, we have
\begin{align*}
    \mathcal{L}_{\mathrm{error}}(\psi) = O\lr{M^{\frac{3}{4}}q^{-\frac{7}{8}+\epsilon}}.
\end{align*}
\end{prop}
The main focus is to improve the error term for the second mollified moment, which is of the form
\begin{align} \label{eqn:secondmollifiedmoment}
& \mathcal{Q}_{\mathrm{error}}^*(\psi)  = \frac{4\pi}{q} \sum_{d_1,l_1,e_1} \sum_{d_2,l_2,e_2} \frac{\mu(d_1e_1)\mu(d_2e_2) \mu^2(d_1l_1e_1) \mu^2(d_2l_2e_2) }{d_1d_2l_1l_2\sqrt{e_1e_2}} \psi(d_1l_1^2e_1) \psi(d_2l_2^2e_2) \sum_{(c,q)=1} \frac{1}{c} \\ \notag
& \times \sum_{n_1,n_2} \frac{1}{\sqrt{n_1n_2}} V\lr{\frac{4\pi^2d_1d_2n_1n_2}{q}} J_{k-1}\lr{\frac{4\pi\sqrt{e_1e_2n_1n_2}}{cq}} \\ \notag
& \times  \mathcal{K} \Bigg\{ e\lr{\frac{(d_2l_2)^2 e_2n_2 + (d_1l_1)^2 e_1n_1}{d_1d_2l_1l_2cq}}  \sumstar_{x\mod{c}}  e\lr{\frac{\bar{q}(d_1l_1x - d_2l_2) e_2n_2}{d_1l_1c}} e\lr{\frac{\bar{q}(d_2l_2\bar{x} - d_1l_1) e_1n_1}{d_2l_2c}}  \Bigg\} \notag
\end{align}
with 
\begin{align} \label{eqn:OperatorKappa}
    \mathcal{K}(f) = i^{-k}f + i^k\overline{f} = 2\mathrm{Re}(i^{-k}f).
\end{align}
\begin{prop} \label{prop:ErrorTermFrom2ndMollifiedMoment}
With the notation above, we have 
\begin{align*} 
    \mathcal{Q}_{\mathrm{error}}(\psi) =  O\lr{Mq^{-1+\epsilon}}.
\end{align*}
\end{prop}
\end{section}
From Proposition $\ref{prop:ErrorTermFrom1stMollifiedMoment}$ and Proposition $\ref{prop:ErrorTermFrom2ndMollifiedMoment}$, we can extend the mollifier length to $M= q^{\Delta} = q^{1-\epsilon}$ for some $\epsilon>0$. By replacing $\Delta = 1-\epsilon$ in $(\ref{eqn:NonvanishingProportion})$, we then obtain Theorem $\ref{thm:main}$.

\begin{section}{Outline of proof of Proposition \ref{prop:ErrorTermFrom2ndMollifiedMoment}}
For simplicity, we let $d_1=d_2=l_1=l_2=1$ in (\ref{eqn:secondmollifiedmoment}). Consider the sums over $e_1,e_2, n_1$, and $n_2$ in dyadic intervals, the illustrative ranges roughly look like
\begin{align*}
    \mathcal{Q}_{\mathrm{error}}^*(\psi) & \approx \frac{1}{qM\sqrt{N_1N_2}} \sumtwo_{e_1, e_2\asymp M}  \mu(e_1)\mu(e_2) \sum_{(c,q)=1} \frac{1}{c}\sumtwo_{\substack{n_1\asymp N_1, n_2\asymp N_2 \\ N_1N_2\asymp q}} J_{k-1}\lr{\frac{4\pi\sqrt{e_1e_2n_1n_2}}{cq}} \\
    & \times  e\lr{\frac{e_1n_1}{cq}}e\lr{\frac{e_2n_2}{cq}} \sumstar_{x\mod{c}} e\lr{\frac{\overline{q}(x-1)e_2n_2}{c}} e\lr{\frac{\overline{q}(\overline{x}-1)e_1n_1}{c}}.
\end{align*}
Let $\mathcal{C}:=\frac{M\sqrt{N_1N_2}}{q}$ be the transition region for the Bessel function. We can split the sum over $c$ in two ranges.
\begin{align*}
    \sum_{(c,q)=1} = \sum_{\substack{c\leq \mathcal{C}\\ (c,q)=1}} + \sum_{\substack{c>\mathcal{C} \\ (c,q)=1}}.
\end{align*}
Without loss of generality, we will assume $N_2\leq N_1$. When $c>\mathcal{C}$, the exponential factors $e\lr{\frac{e_1n_1}{cq}}$ and $e\lr{\frac{e_2n_2}{cq}}$ can be treated as smooth functions. Then it is effective to apply Poisson summation to the sums over $n_i$ if 
\begin{align*}
    \frac{c}{N_i} \ll N_i \iff c\ll N_i^2.
\end{align*}
This leads us to split the sum over $c$ as follows
\begin{align*}
    \sum_{\substack{c>\mathcal{C}\\(c,q)=1}} = \sum_{\substack{\mathcal{C}\leq c< N_2^2\\ (c,q)=1}} + \sum_{\substack{N_2^2\leq  c< N_1^2\\ (c,q)=1}} + \sum_{ \substack{N_1^2\leq c \\(c,q)=1}} =:\mathcal{R}_1 + \mathcal{R}_2 + \mathcal{R}_3.
\end{align*}
By replacing the Bessel function with $(\ref{eqn:Besselsmall})$, we then let $\eta: = (x-1,c)= (\overline{x}-1,c)$. For $\mathcal{R}_1$, we apply Poisson summation to the sums over $n_1$ and $n_2$.
\begin{align*}
    \mathcal{R}_1 & \approx \frac{(M^2N_1N_2)^{\frac{k}{2}-1}N_1N_2}{q^{k}} \sum_{\substack{1\leq \eta < N_2^2\\ (\eta,q)=1}} \frac{1}{\eta^k} \sum_{\substack{\frac{\mathcal{C}}{\eta} \leq c< \frac{N_2^2}{\eta} \\ (c,q)=1}} \frac{1}{c^k} \sumstar_{\substack{x\mod{\eta c} \\ x\equiv 1\mod{\eta}}} \sum_{|k_1|\ll \frac{c}{N_1}} \sum_{|k_2|\ll \frac{c}{N_2}} \\
    & \times \sum_{e_1\asymp M} \mu(e_1) \delta\Big(e_1\equiv -k_1q \overline{\lr{\frac{\overline{x}-1}{\eta}}} \mod{c}\Big) \int_{\mathbb{R}} F(y)e\lr{\frac{e_1N_1y}{\eta cq}} e\lr{-\frac{k_1N_1y}{c}} \;dy \\
    & \times \sum_{e_2\asymp M} \mu(e_2) \delta\Big(e_2\equiv -k_2q \overline{\lr{\frac{x-1}{\eta}}} \mod{c}\Big) \int_{\mathbb{R}} F(z)e\lr{\frac{e_2N_2z}{\eta cq}} e\lr{-\frac{k_2N_2z}{c}} \;dz,
\end{align*}
where $F$ is a smooth real-valued function that is compactly supported. After separating the diagonal and off-diagonal terms in $\mathcal{R}_1$, we can write
\begin{align*}
   \mathcal{R}_1 = \mathcal{R}_{1,\mathrm{D}} + \mathcal{R}_{1,\mathrm{OD}}
\end{align*}
with $\mathcal{R}_{1,\mathrm{D}}$ representing the contribution from the double-zero harmonics $k_1=k_2=0$. For the remaining terms, we use the Cauchy-Schwarz inequality to derive that
\begin{align*}
    \mathcal{R}_{1,\mathrm{OD}} \ll Mq^{-1+\epsilon}.
\end{align*}
For $\mathcal{R}_2$, we apply Poisson summation to the sum over $n_1$. Then the Cauchy-Schwarz and additive Large Sieve inequalities give us that
\begin{align*}
    \mathcal{R}_2 = \mathcal{R}_{2,\mathrm{D}} + \mathcal{R}_{2,\mathrm{OD}} \ll Mq^{-1+\epsilon}.
\end{align*}
For $\mathcal{R}_3$, we apply the Cauchy-Schwarz and additive Large Sieve inequalities to get that
\begin{align*}
    \mathcal{R}_3 \ll Mq^{-1+\epsilon}.
\end{align*} 
Thus, we can conclude
\begin{align*}
\mathcal{Q}_{\text{error}}^*(\psi) = \mathcal{R}_{1,D} + O(Mq^{-1+\epsilon}).
\end{align*}

When $c\leq \mathcal{C}$, we have both the discrete conductor $c$ and the Archimedean conductor $\frac{e_1n_1}{cq}\ll \frac{MN_1}{cq}$ associated to the sum over $n_1$. For $M<q$, Poisson summation says that the dual sum is dominated by the zero harmonic since its length is
\begin{align*}
    \ll \frac{c\cdot \frac{MN_1}{cq}}{N_1} = \frac{M}{q} \ll q^{-\epsilon}.
\end{align*}
By replacing the Bessel function with (\ref{eqn:Bessellarge}), then
\begin{align*}
    \mathcal{Q}_{\mathrm{error}}^*(\psi) & \approx \frac{N_1}{qM\sqrt{N_1N_2}} \sum_{1\leq \eta\leq \mathcal{C}} \frac{1}{\eta} \sum_{c\leq\frac{\mathcal{C}}{\eta}} \frac{1}{c} \sum_{e_1\asymp M}\mu(e_1) \delta\Big(e_1\equiv 0\mod{c}\Big) \sumstar_{\substack{x\mod{\eta c} \\ x\equiv 1\mod{\eta}}} \sum_{e_2\asymp M}\mu(e_2)   \\
    & \times \sum_{n_2\asymp N_2} e\lr{\frac{e_2n_2}{\eta cq}} e\lr{\frac{\overline{q}(x-1)e_2n_2}{\eta c}} \int_{\mathbb{R}} F(y) e\lr{\frac{e_1N_1y}{\eta cq}+ \frac{2\pi\sqrt{e_1e_2N_1n_2y}}{\eta cq}}\; dy.
\end{align*}
Since $\eta c\leq \mathcal{C}$, the phase function inside the $y$ integral is bounded below by
\begin{align*}
\frac{e_1N_1y}{\eta cq} + \frac{M\sqrt{N_1N_2}}{\eta cq} \gg \frac{MN_1}{q}\cdot \frac{q}{M\sqrt{N_1N_2}} = \lr{\frac{N_1}{N_2}}^{\frac{1}{2}}.
\end{align*}
Then the stationary phase method says that the $y$ integral has negligible contribution unless $N_1\asymp N_2$. If so, we can apply Poisson summation to the sum over $n_2$, whose dual sum will also be dominated by the zero harmonic $k_2=0$. To complete the proof, we will follow the argument in the work of Chandee and Li \cite{CL} to show the contribution of the double-zero harmonics $k_1=k_2=0$ is negligible.
\end{section}
\vspace{0.1cm}

{\bf Acknowledgments.} I would like to thank my advisor Xiannan Li for his encouragement and many helpful insights.

\begin{section}{Preliminaries}
We first introduce some relevant properties of Bessel functions.
\begin{lem} 
We have
\begin{align} \label{eqn:Bessellarge}
J_{k-1}(2\pi x) = \frac{1}{\pi \sqrt{x}} \Bigg\{ W(2\pi x) e\lr{x-\frac{k}{4}+\frac{1}{8}} +\overline{W}(2\pi x) e\lr{-x+\frac{k}{4} - \frac{1}{8}} \Bigg\}, 
\end{align}
where $W^{(j)}(x) \ll_{j,k} x^{-j}$. Moreover,
\begin{align} \label{eqn:Besselsmall}
J_{k-1}(2x) = \sum_{\ell = 0}^{\infty} (-1)^{\ell} \frac{x^{2\ell +k-1}}{\ell ! (\ell+k-1)!},
\end{align}
and 
\begin{align} \label{eqn:boundsforBessel}
J_{k-1}(x) \ll \mathrm{min}(x^{-\frac{1}{2}},x^{k-1}).
\end{align}
\end{lem}
We refer the reader to \cite{W} for more details about these results. After applying Poisson summation, we would like to separate the diagonal and off-diagonal terms. When analyzing the diagonal terms, we will follow a similar argument in \cite[Section $7$]{CL}. Here, we record some important results \cite[Lemma 7.1 $\&$ 7.2 $\&$ 7.3]{CL} that will be used later.
\begin{lem} \label{lem:CRT}
Let $(a,\ell)=1$. We have
\begin{align*}
 \sumstar_{\substack{x\mod{c\ell} \\ x\equiv a\mod{\ell}} } 1 = c\prod_{\substack{p\mid c \\ p\nmid \ell}} \lr{1-\frac{1}{p}} = \phi(c) \prod_{p\mid (\ell,c)} \lr{1-\frac{1}{p}}^{-1}.
\end{align*}
\end{lem}

\begin{lem} \label{lem:PoissonSummation}
Let $\alpha, \beta,y,z$ be nonnegative real numbers satisfying $\alpha y, \beta z\ll q^2$ and define
\begin{align} \label{eqn:etaSum}
T = T(y,z,\alpha,\beta) := \sum_{\delta=1}^{\infty} \frac{1}{\delta} J_{k-1}\lr{\frac{4\pi \sqrt{\alpha\beta yz}}{\delta}} \mathcal{K} e\lr{\frac{\alpha y}{\delta} + \frac{\beta z}{\delta}}.
\end{align} 
Further, let $L = q^{100}$ and $w$ be a smooth function on $\mathbb{R}^+$ with $w(x) =1$ if $0\leq x\leq 1$, and $w(x) = 0$ if $x>2$. Then for any $A>0$, we have
\begin{align*}
T = 2\pi \sum_{\ell =1}^{\infty} w\lr{\frac{\ell}{L}} & J_{k-1}\lr{4\pi \sqrt{\alpha y \ell}} J_{k-1}\lr{4\pi \sqrt{\beta z\ell}} \\
 & - 2\pi \int_{0}^{\infty} w\lr{\frac{\ell}{L}} J_{k-1} \Big(4\pi\sqrt{\alpha y\ell} \Big) J_{k-1} \lr{4\pi\sqrt{\beta z\ell} } \; d\ell + O_A(q^{-A}).
\end{align*}
\end{lem}
The next lemma deals with the sum and the integral involving $\ell$.
\begin{lem} \label{lem:Difference}
Let $w$ be a smooth function on $\mathbb{R}^+$ with $w(x) =1$ if $0\leq x\leq 1$, and $w(x)=0$ if $x>2$. Also let $\gamma$ be a complex number with $\mathrm{Re}(\gamma) \ll \frac{1}{\log q}, \mathrm{Re}(\gamma)<0$, and $L =q^{100}$. Then
\begin{align*}
\sum_{\ell=1}^{\infty} w\lr{\frac{\ell}{L}}\frac{1}{\ell^{1+\gamma}} - \int_{0}^{\infty} w\lr{\frac{\ell}{L}} \frac{1}{\ell^{1+\gamma}} \; d\ell = \zeta(1+\gamma) + O(q^{-20}).
\end{align*}
\end{lem}

Using Lemma \ref{lem:PoissonSummation} and Lemma \ref{lem:Difference}, we derive the following corollary. 
\begin{cor} \label{cor:BesselSum}
Let $\alpha,\beta,y,z$ be nonnegative real numbers satisfying $\alpha y,\beta z\ll q^2$ and $X\ll q$ be a fixed real parameter. For $V(x)$ defined as in $(\ref{eqn:V})$ and $T(y,z, \alpha,\beta)$ defined as in $(\ref{eqn:etaSum})$, we consider
\begin{align} \label{eqn:BesselSum2}
T_1(a,b,\alpha,\beta; X) := \iint_{\mathbb{R}^2} y^a z^bV\lr{\frac{4\pi^2 yzX}{q}}  T(y,z, \alpha,\beta) \; dydz.
\end{align}
If $-\frac{1}{2}\leq a,b< \frac{1}{2}$ and $\mathrm{Re}(1+a+b-\sigma)\ll \frac{1}{\log q}$ with $\sigma>0$, then
\begin{align*}
T_1(a,b,\alpha,\beta; X)  & = \frac{ \alpha^{-a-1} \beta^{-b-1}}{ i(2\pi)^{4+2a+2b} } \int_{(\sigma)} \lr{\frac{4\pi^2\alpha\beta q}{X}}^{s} G^2(s) \frac{\Gamma^2(\frac{k}{2}+s) \Gamma(\frac{k}{2}+\frac{1}{2}+a-s) \Gamma(\frac{k}{2}+\frac{1}{2}+b-s) }{\Gamma^2(\frac{k}{2}) \Gamma(\frac{k}{2}-\frac{1}{2}-a+s)  \Gamma(\frac{k}{2}-\frac{1}{2}-b+s)  } \\
& \times \zeta(2+a+b-2s) \;\frac{ds}{s}+ O(q^{-20}).
\end{align*}
\end{cor}
\begin{proof}
By $(\ref{eqn:V})$, we have
\begin{align*}
    T_1(a,b,\alpha,\beta;X) = \iint_{\mathbb{R}^2} \frac{1}{2\pi i} \int_{(2)} \lr{\frac{4\pi^2yzX}{q}}^{-s} \frac{\Gamma^2(\frac{k}{2}+s)}{\Gamma^2(\frac{k}{2})}G^2(s) \; \frac{ds}{s} \; y^a z^b T(y,z,\alpha,\beta)  \;dydz.
\end{align*}
By writing $s=2+it$, we truncate the $t$ integral in two ranges: $|t|\leq q^{\epsilon}$ and $|t|>q^{\epsilon}$.
\begin{align*}
    & \int_{(2)} \lr{\frac{q}{4\pi^2yzX}}^s \frac{\Gamma^2(\frac{k}{2}+s)}{\Gamma^2(\frac{k}{2})} G^2(s) \frac{ds}{s} \\
    & = \lr{\frac{q}{4\pi^2yzX}}^2 \frac{1}{\Gamma^2(\frac{k}{2})} \int_{-\infty}^{\infty} \lr{\frac{q}{4\pi^2yzX}}^{it} \frac{\Gamma^2(\frac{k}{2}+2+it)G^2(2+it)}{2+it} \; dt \\
    & = \lr{\frac{q}{4\pi^2yzX}}^2 \frac{1}{\Gamma^2(\frac{k}{2})} \Bigg\{ \int_{|t|\leq q^{\epsilon}} + \int_{|t|>q^{\epsilon}} \Bigg\}  \lr{\frac{q}{4\pi^2yzX}}^{it} \frac{\Gamma^2(\frac{k}{2}+2+it)G^2(2+it)}{2+it} \; dt =: \mathcal{I}_{|t|\leq q^{\epsilon}} + \mathcal{I}_{|t|>q^{\epsilon}}.
\end{align*}
By Stirling's formula, the $\Gamma$ function decays exponentially along with the vertical line so the contribution from $\mathcal{I}_{|t|>q^{\epsilon}}$ is negligible. Using Fubini's Theorem, we switch the order of integration and then apply Lemma \ref{lem:PoissonSummation} to get that
\begin{align*}
& T_1(a,b,\alpha,\beta; X)  = \frac{1}{2\pi i} \int_{(2)} \lr{\frac{q}{4\pi^2 X}}^{s} \frac{\Gamma^2(\frac{k}{2}+s)}{\Gamma^2(\frac{k}{2})} G^2(s) \iint_{\mathbb{R}^2} y^{a-s} z^{b-s} \Bigg\{ 2\pi \sum_{\ell=1}^{\infty} w\lr{\frac{\ell}{L}} J_{k-1}\lr{4\pi \sqrt{\alpha y\ell}} \\
& \times J_{k-1}\lr{4\pi \sqrt{\beta z\ell}}   - 2\pi \int_{0}^{\infty} w\lr{\frac{\ell}{L}} J_{k-1}\Big(4\pi \sqrt{\alpha y\ell}\Big) J_{k-1}\lr{4\pi \sqrt{\beta z\ell}} \; d\ell + O_A(q^{-A})\Bigg\} \; dydz\frac{ds}{s}.
\end{align*}
To evaluate both $y$ and $z$ integrals, we use Equation $707.14$ in \cite{GR}.
\begin{align*}
\int_{0}^{\infty} v^{\mu} (vk)^{\frac{1}{2}} J_{\nu}(vk)\; dv = 2^{\mu+\frac{1}{2}} k^{-\mu-1} \frac{\Gamma(\frac{\mu}{2}+\frac{\nu}{2}+\frac{3}{4})}{\Gamma(\frac{\nu}{2}-\frac{\mu}{2}+\frac{1}{4})},
\end{align*}
for $-\mathrm{Re}(\nu)-\frac{3}{2} < \mathrm{Re}(\mu)<0$. After some arrangement, we derive that
\begin{align*}
& T_1(a,b,\alpha,\beta;X)= \frac{\alpha^{-a-1}\beta^{-b-1}}{i(2\pi)^{2a+2b+4}} \int_{(2)} \lr{\frac{4\pi^2\alpha\beta q}{X}}^{s} G^2(s) \frac{\Gamma^2(\frac{k}{2}+s) \Gamma(\frac{k}{2}+\frac{1}{2}+a-s) \Gamma(\frac{k}{2}+\frac{1}{2}+b-s)}{\Gamma^2(\frac{k}{2}) \Gamma(\frac{k}{2}-\frac{1}{2}-a+s) \Gamma(\frac{k}{2}-\frac{1}{2} -b+s)} \\
& \times \Bigg\{ \sum_{\ell=1}^{\infty} w\lr{\frac{\ell}{L}}\frac{1}{\ell^{1+(1+a+b-2s)}} - \int_{0}^{\infty} w\lr{\frac{\ell}{L}} \frac{1}{\ell^{1+(1+a+b-2s)}}  \; d\ell \Bigg\} \frac{ds}{s} + O_{A}(q^{-A}).
\end{align*}
Shift the $s$-contour to $\mathrm{Re}(s)=\sigma>0$ such that $\mathrm{Re}(1+a+b-2s) \ll \frac{1}{\log q}$, we then apply Lemma \ref{lem:Difference} to obtain the desired result.
\end{proof}
\end{section}

\begin{section}{Proof of Proposition \ref{prop:ErrorTermFrom1stMollifiedMoment}}
From Lemma \ref{lem:orthogonalityandPetersson}, the error term in the first mollified moment looks like
\begin{align*}
    \mathcal{L}_{\mathrm{error}}(\psi) = \sumtwo_{\substack{m,l \\ ml^2\leq M}} \frac{\mu(m)\mu^2(ml)}{\sqrt{m} \;l}\psi(ml^2)\mathcal{A}(m,l),
\end{align*}
where
\begin{align*}
    \mathcal{A}(m,l) & = \frac{2\pi}{q} \sum_{\substack{(n,q)=1}} \frac{1}{\sqrt{n}} U\lr{\frac{2\pi n}{\sqrt{q}}} \sum_{(c,q)=1} \frac{1}{c} J_{k-1}\lr{\frac{4\pi\sqrt{mn}}{cq}} S\lr{n\overline{q},m\overline{q};c} \mathcal{K}e\lr{\frac{n^2l\overline{c}+m\overline{lnc}}{q}}\\
    & - \frac{2\pi}{q^{\frac{3}{2}}} \sum_{(n,q)=1} \frac{1}{\sqrt{n}} U\lr{\frac{2\pi n}{\sqrt{q}}} \sum_{(c,q)=1} \frac{1}{c} S(n,m\overline{q};c) \sum_{\epsilon=\pm 1} \epsilon S(m\overline{c},\epsilon\overline{l};q) J_{k-1}\lr{\frac{4\pi\sqrt{mn}}{c\sqrt{q}}} + O\lr{mq^{-\frac{13}{4}+\epsilon}} .
\end{align*}
By using $(\ref{eqn:boundforsmoothcutoff}), (\ref{eqn:boundsforBessel})$, and Weil's bound for Kloosterman sum:
\begin{align*}
    |S(m,n;c)|\leq \tau(c)\sqrt{(m,n,c)} c^{\frac{1}{2}},
\end{align*}
one can derive the following bound for the first factor:
\begin{align*}
   \mathcal{L}_{\text{error},\mathrm{I}}(\psi) \ll \frac{1}{q} \sum_{l\leq \sqrt{M}} \frac{1}{l} \sum_{m\leq M/l^2} \frac{1}{\sqrt{m}} \sum_{n\ll \sqrt{q}} \frac{1}{\sqrt{n}} \sum_{(c,q)=1} \frac{1}{c^{\frac{1}{2}-\epsilon}} \sqrt{(m,n,c)} \min\Bigg\{ \lr{\frac{\sqrt{mn}}{cq}}^{-\frac{1}{2}}, \lr{\frac{\sqrt{mn}}{cq}}^{k-1} \Bigg\}.
\end{align*}
Let $d=(m,n,c)$, a change of variables will give us that
\begin{align*}
    & \mathcal{L}_{\text{error},\mathrm{I}}(\psi) \\
    & \ll \frac{1}{q} \sum_{l\leq \sqrt{M}} \frac{1}{l} \sum_{d\ll \min\{M/l^2,\sqrt{q}\}} \frac{1}{d^{1-\epsilon}} \sum_{m\leq \frac{M}{l^2d}} \frac{1}{\sqrt{m}} \sum_{n\ll \frac{\sqrt{q}}{d}} \frac{1}{\sqrt{n}} \sum_{(c,q)=1} \frac{1}{c^{\frac{1}{2}-\epsilon}} \min\Bigg\{ \lr{\frac{\sqrt{mn}}{cq}}^{-\frac{1}{2}}, \lr{\frac{\sqrt{mn}}{cq}}^{k-1} \Bigg\}.
\end{align*}
For $M < q$, we have $c\leq \frac{\sqrt{mn}}{q} \ll \frac{M^{\frac{1}{2}}}{q^{\frac{3}{4}}} \ll  q^{-\epsilon}$ so the sum over $c$ is empty when $\frac{\sqrt{mn}}{cq}\geq 1$. If $\frac{\sqrt{mn}}{cq}<1$, we obtain that
\begin{align*}
     & \mathcal{L}_{\text{error},\mathrm{I}}(\psi) \\
     & \ll \frac{1}{q} \sum_{l\leq \sqrt{M}} \frac{1}{l} \sum_{d\ll \min\{M/l^2,\sqrt{q}\}} \frac{1}{d^{1-\epsilon}} \sum_{m\leq \frac{M}{l^2d}} \frac{1}{\sqrt{m}} \sum_{n\ll \frac{\sqrt{q}}{d}} \frac{1}{\sqrt{n}} \lr{\frac{\sqrt{mn}}{q}}^{k-1} \sum_{\substack{\frac{\sqrt{mn}}{q}<c \\ (c,q)=1}} \frac{1}{c^{k-\frac{1}{2}-\epsilon}} \ll M^2 q^{-3+\epsilon} \ll q^{-1+\epsilon}.
\end{align*}
For the second factor, we divide it into two cases to consider.

\noindent Case $1$: $\frac{\sqrt{mn}}{c\sqrt{q}}\leq 1$. In this case, we have
\begin{align*} 
  \mathcal{L}_{\mathrm{error},\mathrm{II}}(\psi)
    & \ll \frac{1}{q} \sum_{l\leq \sqrt{M}} \frac{1}{l} \sum_{d\ll \min\{M/l^2,\sqrt{q}\}} \frac{1}{d^{1-\epsilon}} \sum_{m\leq \frac{M}{l^2d}} \frac{1}{\sqrt{m}} \sum_{n\ll \frac{\sqrt{q}}{d}} \frac{1}{\sqrt{n}} \sum_{\substack{(c,q)=1\\ \frac{\sqrt{mn}}{\sqrt{q}} \leq c}} \frac{1}{c^{\frac{1}{2}-\epsilon}} \lr{\frac{\sqrt{mn}}{c\sqrt{q}}}^{k-1}  \\
    & \ll \frac{1}{q^{\frac{k}{2}+\frac{1}{2}}} \sum_{l\leq \sqrt{M}} \frac{1}{l} \sum_{d\ll \min\{M/l^2,\sqrt{q}\}} \frac{1}{d^{1-\epsilon}} \sum_{a\ll \frac{M\sqrt{q}}{l^2d^2}} a^{\frac{k}{2}-1} \min\Bigg\{ 1, \lr{\frac{a}{q}}^{-\frac{k}{2}+\frac{1}{4}} \Bigg\} \ll q^{-\frac{1}{2}+\epsilon}.
\end{align*}
Case $2$: $\frac{\sqrt{mn}}{c\sqrt{q}}>1$. In this case, we have
\begin{align*} 
\mathcal{L}_{\mathrm{error},\mathrm{II}}(\psi)
    & \ll \frac{1}{q} \sum_{l\leq \sqrt{M}} \frac{1}{l} \sum_{d\ll \min\{M/l^2,\sqrt{q}\}} \frac{1}{d^{1-\epsilon}} \sum_{m\leq \frac{M}{l^2d}} \frac{1}{\sqrt{m}} \sum_{n\ll \frac{\sqrt{q}}{d}} \frac{1}{\sqrt{n}} \sum_{\substack{(c,q)=1\\ c<\frac{\sqrt{mn}}{\sqrt{q}}}} \frac{1}{c^{\frac{1}{2}-\epsilon}} \lr{\frac{\sqrt{mn}}{c\sqrt{q}}}^{-\frac{1}{2}}  \\
    & \ll \frac{1}{q^{\frac{5}{4}}} \sum_{l\leq \sqrt{M}} \frac{1}{l} \sum_{d\ll \min\{M/l^2,\sqrt{q}\}} \frac{1}{d^{1-\epsilon}} \sum_{m\leq \frac{M}{l^2d}} \frac{1}{m^{\frac{1}{4}}} \sum_{n\ll \frac{\sqrt{q}}{d}} \frac{1}{n^{\frac{1}{4}}} \ll M^{\frac{3}{4}} q^{-\frac{7}{8}+\epsilon}.
\end{align*}
Lastly, the third factor is bounded by
\begin{align*}
\sum_{l \leq\sqrt{M}} \frac{1}{l} \sum_{m\leq M/l^2} \frac{1}{\sqrt{m}} \cdot m q^{-\frac{13}{4}+\epsilon} \ll M^{\frac{3}{2}} q^{-\frac{13}{4}+\epsilon}.
\end{align*}
Putting all these contributions together, we conclude that
\begin{align*}
   \mathcal{L}_{\mathrm{error}}(\psi) =  O\lr{ q^{-1+\epsilon} + q^{-\frac{1}{2}+\epsilon} + M^{\frac{3}{4}}q^{-\frac{7}{8}+\epsilon} + M^{\frac{3}{2}}q^{-\frac{13}{4}+\epsilon}}.
\end{align*}
This completes the proof.
    
\end{section}

\begin{section}{Proof of Proposition \ref{prop:ErrorTermFrom2ndMollifiedMoment}}
After applying Lemma $\ref{lem:orthogonalityandPetersson}$ to the second mollified moment, we encounter the error term
\begin{align*}
    & \mathcal{Q}_{\text{error}}(\psi)  = \frac{4\pi}{q} \sum_{d_1,l_1,e_1} \sum_{d_2,l_2,e_2} \frac{\mu(d_1e_1)\mu(d_2e_2)\mu^2(d_1l_1e_1)\mu^2(d_2l_2e_2)}{d_1d_2l_1l_2\sqrt{e_1e_2}} \psi(d_1l_1^2e_1)\psi(d_2l_2^2e_2) \sum_{c=1}^{\infty} \frac{1}{c} \\
    & \times \sum_{n_1,n_2} \frac{1}{\sqrt{n_1n_2}} V\lr{\frac{4\pi^2d_1d_2n_1n_2}{q}} J_{k-1}\lr{\frac{4\pi\sqrt{e_1e_2n_1n_2}}{cq}}\mathcal{K} \sumstar_{\substack{x\mod{cq} \\ x\equiv \overline{d_1l_1}d_2l_2 \mod{q}}} e\lr{\frac{e_1n_1\overline{x} + e_2n_2x}{cq}}.
\end{align*}
Let $\mathcal{Q}_{\mathrm{error}}^{**}(\psi)$ denote the terms with $(c,q)>1$, then we use  $(\ref{eqn:boundsforBessel})$ to derive that
\begin{align*}
    \mathcal{Q}_{\mathrm{error}}^{**}(\psi) \ll \frac{1}{q^{1-\epsilon}} \sum_{e_1\leq M} \sum_{e_2\leq M} \frac{1}{\sqrt{e_1e_2}} \sum_{n_1n_2\leq q} \frac{1}{\sqrt{n_1n_2}} \sum_{q\mid c} \min\Bigg\{ \lr{\frac{\sqrt{e_1e_2n_1n_2}}{cq}}^{-\frac{1}{2}}, \lr{\frac{\sqrt{e_1e_2n_1n_2}}{cq}}^{k-1}\Bigg\}.
\end{align*}
Note that the sum over $c$ becomes empty when $M<q$, so we have
\begin{align} \label{eqn:qdividesc}
    & \mathcal{Q}_{\text{error}}^{**}(\psi) \\
    & \ll \frac{1}{q^{1-\epsilon}} \sum_{e_1\leq M} \sum_{e_2\leq M} \frac{1}{\sqrt{e_1e_2}} \sum_{n_1n_2\leq q} \frac{1}{\sqrt{n_1n_2}} \lr{\frac{\sqrt{e_1e_2n_1n_2}}{q^2}}^{k-1} \sum_{\frac{\sqrt{e_1e_2n_1n_2}}{q^2}\leq c} \frac{1}{c^{k-1}} \ll M^k q^{-\frac{3k}{2}+1+\epsilon} \ll Mq^{-\frac{13}{10}+\epsilon} \notag
\end{align}
for $k\geq 5$. For the terms with $(c,q)=1$, we use the following lemma \cite[Lemma $5.3$]{CL} to reduce the conductor.
\begin{lem} \label{lem:ReduceTheConductor} (treatment of the exponential sum). Assume that $(c,q)=1$ and let
\begin{align*}
    Y: = \sumstar_{\substack{ a\mod{cq} \\ a\equiv \overline{a_1b_1}a_2b_2\mod{q}}} e\lr{\frac{au+\overline{a}v}{cq}}.
\end{align*}
Then we have
\begin{align*}
    Y = e\lr{\frac{(a_2b_2)^2u+(a_1b_1)^2v}{a_1a_2b_1b_2cq}} \sumstar_{x\mod{c}} e\lr{\frac{\overline{q}(a_1b_1x-a_2b_2)u}{a_1b_1c}} e\lr{\frac{\overline{q}(a_2b_2\overline{x}-a_1b_1)v}{a_2b_2c}}.
\end{align*}
\end{lem}
Now it suffices to analyze $(\ref{eqn:secondmollifiedmoment})$. Let $F$ be a smooth partition of unity such that
\begin{align*}
\sumd_{H} F\lr{\frac{h}{H}} = 1,
\end{align*}
where $F$ is supported in $[\frac{1}{2},3]$ and $\sumd_{H}$ denotes a dyadic sum over $H=2^i,i\geq 0$. Then we consider the dyadic sums decomposition for ($\ref{eqn:secondmollifiedmoment}$)
\begin{align*}
\mathcal{Q}_{\mathrm{error}}^*(\psi)  = \sumd_{\substack{E_1,E_2,N_1,N_2 \\ 1\leq E_1, E_2\leq M \\ 1\leq N_1N_2\leq q}} \mathcal{Q}_{\mathrm{error}}^*(E_1,E_2,N_1,N_2),
\end{align*}
where
\begin{align*}
\mathcal{Q}_{\mathrm{error}}^*(E_1,E_2,N_1,N_2) & := \frac{4\pi}{q}\sum_{d_1,l_1,e_1} \sum_{d_2,l_2,e_2} \frac{\mu(d_1e_1)\mu(d_2e_2) \mu^2(d_1l_1e_1) \mu^2(d_2l_2e_2) }{ d_1d_2l_1l_2 \sqrt{e_1e_2}} \psi(d_1l_1^2e_1) \psi(d_2l_2^2e_2)  \\
& \times F\lr{\frac{e_1}{E_1}} F\lr{\frac{e_2}{E_2}} \sum_{(c,q)=1} \frac{1}{c} \sumstar_{x\mod{c}} \Bigg\{ \mathcal{H}_q^{+} + \mathcal{H}_q^- \Bigg\} 
\end{align*}
with
\begin{align} \label{eqn:originalsums}
\mathcal{H}_q^{\pm}  & := i^{\mp k} \sum_{n_1,n_2} \frac{1}{\sqrt{n_1n_2}} F\lr{\frac{n_1}{N_1}} F\lr{\frac{n_2}{N_2}}V\lr{\frac{4\pi^2d_1d_2n_1n_2}{q}}  J_{k-1}\lr{\frac{4\pi\sqrt{e_1e_2n_1n_2}}{cq}} \\
& \times  e\lr{\pm \frac{(d_2l_2)^2 e_2n_2 + (d_1l_1)^2 e_1n_1}{d_1d_2l_1l_2cq}}   e\lr{\pm \frac{\bar{q}(d_1l_1x - d_2l_2) e_2n_2}{d_1l_1c}} e\lr{\pm \frac{\bar{q}(d_2l_2\bar{x} - d_1l_1) e_1n_1}{d_2l_2c}} . \notag
\end{align}
By denoting $\mathcal{C} = \frac{\sqrt{E_1E_2N_1N_2}}{q}$, we split the sum over $c$ in two ranges: $c\leq \mathcal{C}$ and $c>\mathcal{C}$.
\begin{align*}
\mathcal{Q}_{\mathrm{error}}^*(E_1,E_2,N_1,N_2) = \mathcal{Q}_{c\leq \mathcal{C}}^*(E_1,E_2,N_1,N_2) + \mathcal{Q}_{c>\mathcal{C}}^*(E_1,E_2,N_1,N_2).
\end{align*}

\subsection{$\mathcal{Q}_{c>\mathcal{C}}^*(E_1,E_2,N_1,N_2)$}
Without loss of generality, we assume $N_2\leq N_1$ and there are two cases we need to consider: $\mathcal{C}\leq N_2^2$ and $\mathcal{C} > N_2^2$.

\subsubsection{$\mathcal{C}\leq N_2^2$} In this case, we further split the sum over $c$ in three ranges.
\begin{align*}
& \mathcal{Q}_{c>\mathcal{C}}^*(E_1,E_2,N_1,N_2) =  \frac{4\pi}{q}\sum_{d_1,l_1,e_1} \sum_{d_2,l_2,e_2} \frac{\mu(d_1e_1)\mu(d_2e_2)\mu^2(d_1l_1e_1) \mu^2(d_2l_2e_2)  }{ d_1d_2l_1l_2\sqrt{e_1e_2}}  \psi(d_1l_1^2e_1) \psi(d_2l_2^2e_2)  \\
& \times F\lr{\frac{e_1}{E_1}}F\lr{\frac{e_2}{E_2}} \Bigg\{ \sum_{ \substack{\mathcal{C} \leq c<N_2^2\\(c,q)=1}} \frac{1}{c} + \sum_{\substack{N_2^2\leq c<N_1^2 \\ (c,q)=1}} \frac{1}{c} + \sum_{\substack{N_1^2\leq c\\(c,q)=1}} \frac{1}{c} \Bigg\} \sumstar_{\substack{x\mod{c} }} \Bigg\{ \mathcal{H}_q^{+} + \mathcal{H}_q^- \Bigg\} =: \mathcal{R}_1^{\pm} + \mathcal{R}_2^{\pm} + \mathcal{R}_3^{\pm}.
\end{align*}
Let $\lambda = (d_1l_1,d_2l_2), d_1l_1 = u_1\lambda, d_2l_2 = u_2\lambda$ with $(u_1,u_2)=1$ and $(u_2\overline{x}-u_1,c) = (u_1x-u_2,c)=\eta$. We then apply Poisson summation to the sums over $n_1$ and $n_2$.
\begin{align*}
     \sum_{\substack{\mathcal{C}\leq c<N_2^2\\ (c,q)=1}} \frac{1}{c} \sumstar_{x\mod{c}} \mathcal{H}_q^{\pm} & = i^{\mp k} (N_1N_2)^{\frac{1}{2}} \sum_{\substack{1\leq \eta<N_2^2 \\ (\eta,q)=1}} \frac{1}{\eta} \sum_{\substack{\frac{\mathcal{C}}{\eta}\leq c<\frac{N_2^2}{\eta} \\ (c,q)=1}} \frac{1}{c} \sumstar_{\substack{x\mod{\eta c}\\ (u_2\overline{x}-u_1,\eta c)=\eta}} \sum_{k_1} \sum_{k_2} \delta\lr{e_1\equiv\mp \alpha \mod{u_2c}} \\ 
    & \times \delta\lr{e_2\equiv \mp \beta \mod{u_1c}}  \mathcal{I}^{\pm}(k_1,k_2)
 \end{align*}
 with
 \begin{align*}
     \alpha = q\lambda\eta k_1 \overline{\lr{\frac{u_2\overline{x}-u_1}{\eta}}}\quad\text{and}\quad \beta = q\lambda\eta k_2 \overline{\lr{\frac{u_1x-u_2}{\eta}}},
 \end{align*}
 and
 \begin{align} \label{eqn:doubleintegrals}
    \mathcal{I}^{\pm}(k_1,k_2) & := \iint_{\mathbb{R}^2} y^{-\frac{1}{2}} z^{-\frac{1}{2}}  F(y) F(z)  V\lr{\frac{4\pi^2d_1d_2N_1N_2yz}{q}} J_{k-1}\lr{\frac{4\pi\sqrt{e_1e_2N_1N_2yz}}{\eta cq}} \\ \notag
    & \times  e\lr{\pm\frac{d_1l_1e_1N_1y}{d_2l_2\eta cq}} e\lr{ \pm\frac{d_2l_2e_2N_2z}{d_1l_1\eta cq}}
    e\lr{-\frac{ k_1N_1y}{u_2c}} e\lr{-\frac{k_2N_2z}{u_1c}} \; dy dz \notag.
\end{align}
 Followed by a similar argument in the proof of Corollary \ref{cor:BesselSum}, we have
\begin{align*}
     \mathcal{I}^{\pm}(k_1,k_2)
     & = \frac{1}{2\pi i} \int_{|t|\leq q^{\epsilon}} \lr{\frac{q}{4\pi^2d_1d_2N_1N_2}}^{\sigma+it} \frac{\Gamma^2(\frac{k}{2}+\sigma+it)}{\Gamma^2(\frac{k}{2})} \frac{G^2(\sigma+it)}{\sigma+it}  \iint_{\mathbb{R}^2} y^{-\frac{1}{2}-\sigma} z^{-\frac{1}{2}-\sigma}  F(y) F(z)    \\
    & \times  J_{k-1}\lr{\frac{4\pi\sqrt{e_1e_2N_1N_2yz}}{\eta cq}} e(\theta(y,k_1)) e(\theta(z,k_2)) \; dy dz dt + O(q^{-A})
\end{align*}
with the phase functions
\begin{align} \label{eqn:phasefunctiony}
    \theta(y,k_1) = -\frac{t\log y}{2\pi} \pm By -Cy\quad\text{with}\quad B = \frac{d_1l_1e_1N_1}{d_2l_2\eta cq}\quad\text{and}\quad C = \frac{k_1N_1}{u_2c},
\end{align}
and 
\begin{align} \label{eqn:phasefunctionz}
    \theta(z,k_2) = -\frac{t\log z}{2\pi} \pm Dz -Ez\quad\text{with}\quad D=\frac{d_2l_2e_2N_2}{d_1l_1\eta cq}\quad\text{and}\quad E=\frac{k_2N_2}{u_1c}.
\end{align}
Take the derivatives with respect to the $y$ and $z$ variables, we have that
    \begin{align*}
        \theta'(y,k_1) = -\frac{t}{2\pi y} \pm B -C\quad\text{and}\quad\theta'(z,k_2) = -\frac{t}{2\pi z}\pm D - E.
    \end{align*}
Note that both $F$ and the Bessel function have bounded derivatives, so if either $\theta'(y,k_1)$ or $\theta'(z,k_2)$ is bounded below by $q^{\epsilon}$, integrating by parts many times can show the contribution of $\mathcal{I}^{\pm}(k_1,k_2)$ is negligible. Now assuming that $\theta'(y,k_1), \theta'(z,k_2)\ll q^{\epsilon}$,
we next would like to separate the diagonal terms from the off-diagonal terms in $\mathcal{I}^{\pm}(k_1,k_2)$. To be more precise, we split
\begin{align*}
    \mathcal{I}^{\pm}(k_1,k_2) = \mathcal{I}^{\pm}(0,0)+ \mathcal{I}^{\pm}(0,k_2\neq 0)+ \mathcal{I}^{\pm}(k_1\neq 0,0)+ \mathcal{I}^{\pm}(k_1\neq 0,k_2\neq 0).
\end{align*}
This also gives us the decomposition of $\mathcal{R}_1^{\pm}$.
\begin{align*}
& \mathcal{R}_1^{\pm} = \frac{4\pi i^{\mp k}}{q} \sum_{d_1,l_1,e_1} \sum_{d_2,l_2,e_2} \frac{\mu(d_1e_1)\mu(d_2e_2)\mu^2(d_1l_1e_1)\mu^2(d_2l_2e_2)}{d_1d_2l_1l_2\sqrt{e_1e_2}} \psi(d_1l_1^2e_1) \psi(d_2l_2^2e_2) F\lr{\frac{e_1}{E_1}} F\lr{\frac{e_2}{E_2}} \\
& \times (N_1N_2)^{\frac{1}{2}} \sum_{\substack{1\leq \eta<N_2^2 \\ (\eta,q)=1}} \frac{1}{\eta} \sum_{\substack{\frac{\mathcal{C}}{\eta}\leq c< \frac{N_2^2}{\eta} \\ (c,q)=1}} \frac{1}{c} \sumstar_{\substack{x\mod{\eta c}\\ (u_2\overline{x}-u_1,\eta c)=\eta}} \sum_{k_1} \sum_{k_2} \delta(e_1\equiv \mp \alpha\mod{u_2c}) \delta(e_2\equiv \mp \beta \mod{u_1c}) \\
& \times \Bigg(\mathcal{I}^{\pm}(0,0) + \mathcal{I}^{\pm}(0,k_2\neq 0) + \mathcal{I}^{\pm}(k_1\neq 0,0) + \mathcal{I}^{\pm}(k_1\neq 0,k_2\neq 0)  \Bigg) + O(q^{-A}) \\
& =: \mathcal{R}_1^{\pm} (0,0) + \mathcal{R}_1^{\pm} (0,k_2\neq 0) + \mathcal{R}_1^{\pm} (k_1\neq 0,0) + \mathcal{R}_1^{\pm}(k_1\neq 0,k_2\neq 0) + O(q^{-A}).
\end{align*}
By symmetry, it suffices to analyze $\mathcal{R}_1^{\pm}(0,k_2\neq 0)$. Recall that
\begin{align*}
    \theta'(y,0) \ll q^{\epsilon} \implies \frac{d_1l_1e_1N_1}{d_2l_2\eta q^{1+\epsilon}} \ll c\quad\text{and}\quad
    |\theta'(z,k_2)| = \Bigg| -\frac{t}{2\pi z} \pm D - \frac{k_2N_2}{u_1c} \Bigg|  \ll q^{\epsilon}.
\end{align*}
There are two cases to consider.

\noindent Case $1$: $| -\frac{t}{2\pi z} \pm D | \asymp t$.
 When $k_2 \gg q^{\epsilon} \frac{u_1c}{N_2}$, we will have $|\theta'(z,k_2)|\gg q^{\epsilon}$, which contradicts the assumption. Therefore we consider only the terms where $k_2\ll q^{\epsilon} \frac{u_1c}{N_2}$. By $(\ref{eqn:boundsforBessel})$ and Stirling's formula, the trivial bound for $\mathcal{I}^{\pm}(k_1,k_2)$ is
 \begin{align*}
     \mathcal{I}^{\pm}(k_1,k_2)\ll q^{\epsilon} \lr{\frac{\sqrt{e_1e_2N_1N_2}}{\eta cq}}^{k-1}.
 \end{align*}
 Then the total contribution from these terms is
 \begin{align*}
     & \ll \frac{(N_1N_2)^{\frac{k}{2}}}{q^{k-\epsilon}} \sum_{d_1,d_2,l_1,l_2} \frac{1}{d_1d_2l_1l_2} \sum_{\substack{1\leq \eta<N_2^2\\ (\eta,q)=1}} \frac{1}{\eta^k} \sum_{\substack{\mathcal{L}_0 \leq c< \frac{N_2^2}{\eta} \\ (c,q)=1}} \frac{1}{c^k} \sumstar_{\substack{x\mod{\eta c}\\ (u_2\overline{x}-u_1,\eta c)=\eta}} \sum_{e_1} e_1^{\frac{k}{2}-1} \delta(e_1\equiv 0\mod{u_2c}) \psi(d_1l_1^2e_1) \\
     & \times F\lr{\frac{e_1}{E_1}} \sum_{k_2\ll q^{\epsilon}\frac{u_1c}{N_2}} \sum_{e_2} e_2^{\frac{k}{2}-1} \delta(e_2\equiv \mp \beta\mod{u_1c}) \psi(d_2l_2^2e_2)F\lr{\frac{e_2}{E_2}}
 \end{align*}
 with $\mathcal{L}_0 = \max\Big\{\frac{\mathcal{C}}{\eta}, \frac{d_1l_1E_1N_1}{d_2l_2\eta q^{1+\epsilon}} \Big\}$. If $\mathcal{L}_0 = \frac{\mathcal{C}}{\eta}$, then we have
 \begin{align*}
     & \mathcal{R}_1^{\pm}(0,k_2\neq 0) \\
     & \ll \frac{(N_1N_2)^{\frac{k}{2}}}{q^{k-\epsilon}} \sum_{\substack{d_1,d_2,l_1,l_2\\ d_1l_1^2\leq \frac{M}{E_1}, d_2l_2^2\leq \frac{M}{E_2}}} \frac{1}{d_1d_2l_1l_2} \sum_{\substack{1\leq \eta < N_2^2 \\ (\eta,q)=1}} \frac{1}{\eta^k} \sum_{\substack{\frac{\mathcal{C}}{\eta}\leq c< \frac{N_2^2}{\eta}\\ (c,q)=1}} \frac{1}{c^k} \frac{\eta c}{\eta} \lr{\frac{E_1^{\frac{k}{2}}}{u_2c}+1} \lr{\frac{E_2^{\frac{k}{2}}}{u_1c}+1} \frac{u_1c}{N_2} \ll \frac{E_2}{q^{1-\epsilon}}.
 \end{align*}
 If $\mathcal{L}_0 = \frac{d_1l_1E_1N_1}{d_2l_2\eta q^{1+\epsilon}}$, then $\mathcal{C}\leq \frac{d_1l_1E_1N_1}{d_2l_2q^{1+\epsilon}} \implies \sqrt{E_2N_2}\leq \frac{d_1l_1}{d_2l_2q^{\epsilon}} \sqrt{E_1N_1}$ so that
 \begin{align*}
     \mathcal{R}_1^{\pm}(0,k_2\neq 0) \ll \frac{(E_1E_2N_1N_2)^{\frac{k}{2}}}{N_2q^{k-\epsilon}} \sum_{\substack{d_1,d_2,l_1,l_2\\ d_1l_1^2\leq \frac{M}{E_1}, d_2l_2^2\leq \frac{M}{E_2}}} \frac{1}{d_1d_2l_1l_2u_2} \sum_{\substack{1\leq \eta < N_2^2\\ (\eta,q)=1}} \frac{1}{\eta^{k}} \sum_{\substack{\frac{d_1l_2E_1N_1}{d_2l_2\eta q^{1+\epsilon}}\leq c<\frac{N_2^2}{\eta} \\ (c,q)=1}} \frac{1}{c^{k}} \ll \frac{E_2}{q^{1-\epsilon}}.
 \end{align*}
 \noindent Case $2$: $|-\frac{t}{2\pi z}\pm D| \asymp D$. Here we only consider the terms where
    \begin{align*}
        \frac{k_2N_2}{u_1c} \asymp \frac{d_2l_2E_2N_2}{d_1l_1\eta cq} \implies k_2 \ll \frac{M}{q}.
    \end{align*}
In fact, we can exclude this case since the main contribution is coming from the zero harmonic $k_2 = 0$ when $M<q$. Thus, we can conclude that
\begin{align} \label{eqn:contributionfromsinglezeroharmonic}
    \mathcal{R}_1^{\pm}(0,k_2\neq 0) \ll \frac{E_2}{q^{1-\epsilon}}.
\end{align}
Now for $\mathcal{R}_1^{\pm}(k_1\neq 0,k_2\neq 0)$, the case we need to consider is when $| -\frac{t}{2\pi y} \pm B | \asymp t$ and $|-\frac{t}{2\pi z}\pm D| \asymp t$. In other words, we consider only the terms where $k_1\ll q^{\epsilon} \frac{u_1c}{N_2}$ and $k_2\ll q^{\epsilon} \frac{u_2c}{N_2}$. Then the total contribution from these terms is
 \begin{align} \label{eqn:contributionfromnonzeroharmonics}
    \mathcal{R}_1^{\pm}(k_1\neq 0, k_2\neq 0) & \ll \frac{(E_1E_2N_1N_2)^{\frac{k}{2}}}{N_1N_2q^{k-\epsilon}} \sum_{\substack{d_1,d_2,l_1,l_2\\ d_1l_1^2\leq \frac{M}{E_1} , d_2l_2^2\leq \frac{M}{E_2}}} \frac{1}{d_1d_2l_1l_2} \sum_{\substack{1\leq \eta<N_2^2 \\ (\eta,q)=1}} \frac{1}{\eta^k} \sum_{\substack{\frac{\mathcal{C}}{\eta}\leq c<\frac{N_2^2}{\eta} \\ (c,q)=1}} \frac{1}{c^{k-1}} \ll \frac{E_1E_2}{q^{2-\epsilon}}. 
\end{align}
Combining $(\ref{eqn:contributionfromsinglezeroharmonic})$ and $(\ref{eqn:contributionfromnonzeroharmonics})$ together, we derive that
\begin{align*}
    \mathcal{R}_1^{\pm} = \mathcal{R}_1^{\pm}(0,0) + O\lr{\frac{E_1}{q^{1-\epsilon}}+ \frac{E_2}{q^{1-\epsilon}} + \frac{E_1E_2}{q^{2-\epsilon}}}.
\end{align*}

For $\mathcal{R}_2^{\pm}$, we apply Poisson summation to the sum over $n_1$.
\begin{align*}
    & \sum_{\substack{N_2^2\leq c<N_1^2 \\ (c,q)=1}} \frac{1}{c} \sumstar_{x\mod{c}} \mathcal{H}_{q}^{\pm}
     = i^{\mp k} N_1^{\frac{1}{2}} \sum_{\substack{1\leq \eta<N_1^2 \\ (\eta,q)=1}} \frac{1}{\eta} \sum_{\substack{\frac{N_2^2}{\eta}\leq c<\frac{N_1^2}{\eta}\\ (c,q)=1}} \frac{1}{c} \sumstar_{\substack{x\mod{\eta c}\\ (u_2\overline{x}-u_1,\eta c)=\eta}} \sum_{k_1} \delta(e_1\equiv \mp \alpha\mod{u_2c}) \\
     & \times \sum_{n_2} \frac{1}{\sqrt{n_2}} F\lr{\frac{n_2}{N_2}} e\lr{\pm \frac{d_2l_2e_2n_2}{d_1l_1\eta cq}} e\lr{\pm\frac{\overline{q}(d_1l_1x-d_2l_2)e_2n_2}{d_1l_1\eta c}} \mathcal{I}^{\pm}(k_1),
\end{align*}
where
\begin{align*}
    \mathcal{I}^{\pm}(k_1):= \int_{\mathbb{R}} y^{-\frac{1}{2}} F(y) V\lr{\frac{4\pi^2 d_1d_2N_1n_2y}{q}} J_{k-1}\lr{\frac{\sqrt{e_1e_2N_1n_2y}}{\eta cq}} e\lr{\pm \frac{d_1l_1e_1N_1y}{d_2l_2\eta cq}} e\lr{-\frac{k_1N_1y}{u_2c}} \; dy.
\end{align*}
Followed by a similar argument in the proof of Corollary \ref{cor:BesselSum}, we then use $(\ref{eqn:Besselsmall})$ for the Bessel function and write
\begin{align} \label{eqn:I}
    \mathcal{I}^{\pm}(k_1) = \sum_{\ell=0}^{\infty}  \frac{(-1)^{\ell}(2\pi)^{2\ell+k-1}}{\ell!(\ell+k-1)!} & \lr{\frac{\sqrt{e_1e_2N_1n_2}}{\eta cq}}^{2\ell+k-1} \frac{1}{2\pi i} \int_{|t|\leq q^{\epsilon}} \lr{\frac{q}{4\pi^2d_1d_2N_1n_2}}^{\sigma+it} \\
    & \times \frac{\Gamma^2(\frac{k}{2}+\sigma+it)G^2(\sigma+it)}{\Gamma^2(\frac{k}{2})(\sigma+it)} \int_{\mathbb{R}} y^{\ell+\frac{k}{2}-1-\sigma} F(y) e\lr{\theta(y,k_1)} \ dydt + O(q^{-A}) \notag 
\end{align}
with $\theta(y,k_1)$ defined as in $(\ref{eqn:phasefunctiony})$. We split
\begin{align*}
\mathcal{I}^{\pm}(k_1) = \mathcal{I}^{\pm}(0) + \mathcal{I}^{\pm}(k_1\neq 0),
\end{align*}
which then gives us the decomposition of $\mathcal{R}_2^{\pm}$.
\begin{align*}
    & \mathcal{R}_2^{\pm} = \frac{4\pi i^{\mp k}}{q} \sum_{d_1,l_1,e_1} \sum_{d_2,l_2,e_2} \frac{\mu(d_1e_1)\mu(d_2e_2)\mu^2(d_1l_1e_1)\mu^2(d_2l_2e_2)}{d_1d_2l_1l_2\sqrt{e_1e_2}}\psi(d_1l_1^2e_1)\psi(d_2l_2^2e_2)F\lr{\frac{e_1}{E_1}} F\lr{\frac{e_2}{E_2}} \\
    & \times N_1^{\frac{1}{2}} \sum_{\substack{1\leq \eta <N_1^2\\(\eta,q)=1}} \frac{1}{\eta} \sum_{\substack{\frac{N_2^2}{\eta}\leq c<\frac{N_1^2}{\eta}\\(c,q)=1}} \frac{1}{c} \sumstar_{\substack{x\mod{\eta c}\\ (u_2\overline{x}-u_1,\eta c)=\eta}} \sum_{k_1} \delta(e_1\equiv \mp \alpha\mod{u_2c}) \\
    & \times \sum_{n_2} \frac{1}{\sqrt{n_2}} F\lr{\frac{n_2}{N_2}} e\lr{\pm \frac{d_2l_2e_2n_2}{d_1l_1\eta cq}} e\lr{\pm \frac{\overline{q}(d_1l_1x-d_2l_2)e_2n_2}{d_1l_1\eta c}} \Bigg\{ \mathcal{I}^{\pm}(0) + \mathcal{I}^{\pm}(k_1\neq 0) \Bigg\} + O(q^{-A}) \\
    & =: \mathcal{R}_2^{\pm}(0) + \mathcal{R}_2^{\pm}(k_1\neq 0) + O(q^{-A}).
\end{align*}
For $\mathcal{R}_2^{\pm}(k_1\neq 0)$, we consider only the terms where $k_2\ll q^{\epsilon} \frac{u_2c}{N_1}$. By applying the Cauchy-Schwarz inequality to the sum over $x$, we obtain that
\begin{align*}
    \mathcal{R}_2^{\pm}(k_1\neq 0) & \ll  \sum_{\ell=0}^{\infty} \frac{(2\pi)^{2\ell+k-1}}{\ell!(\ell+k-1)!} \frac{N_1^{\ell+\frac{k}{2}}}{q^{2\ell+k-\epsilon}} \sum_{d_1,d_2,l_1,l_2} \frac{1}{d_1d_2l_1l_2} \sum_{\substack{1\leq \eta <N_1^2\\ (\eta,q)=1}} \frac{1}{\eta^{2\ell+k}} \sum_{\substack{\frac{N_2^2}{\eta}\leq c< \frac{N_1^2}{\eta} \\ (c,q)=1}} \frac{1}{c^{2\ell+k}} \\
    & \times \int_{|t|\leq q^{\epsilon}} \frac{1}{(1+|t|)^{A}} \Bigg(\sumstar_{\substack{x\mod{\eta c}\\ (u_2\overline{x}-u_1,\eta c)=\eta}} |\mathcal{A}(x)|^2\Bigg)^{\frac{1}{2}} \Bigg( \sumstar_{\substack{x\mod{\eta c}\\ (u_2\overline{x}-u_1,\eta c)=\eta}} |\mathcal{B}_{-\sigma-it}(x;\eta c)|^2\Bigg)^{\frac{1}{2}} \; dt,
\end{align*}
where
\begin{align*}
    \mathcal{A}(x):= \sum_{0<|k_1|\ll q^{\epsilon}\frac{u_2c}{N_1}} \sum_{e_1} \mu(d_1e_1)\mu^2(d_1l_1e_1) e_1^{\ell+\frac{k}{2}-1} \psi(d_1l_1^2e_1) & F\lr{\frac{e_1}{E_1}}  \delta(e_1\equiv \mp \alpha \mod{u_2c}) \\ & \times \int_{\mathbb{R}} y^{\ell+\frac{k}{2}-1-\sigma} F(y) e(\theta(y,k_1)) dy \notag
\end{align*}
and
\begin{align} \label{eqn:secondfactor}
    \mathcal{B}_{\nu}(x;\omega):= \sum_{e_2} \mu(d_2e_2)\mu^2(d_2l_2e_2) & e_2^{\ell+\frac{k}{2}-1}  \psi(d_2l_2^2e_2) F\lr{\frac{e_2}{E_2}}  \\
    & \times \sum_{n_2} n_2^{\ell+\frac{k}{2}-1+\nu} F\lr{\frac{n_2}{N_2}} e\lr{\pm\frac{d_2l_2e_2n_2}{d_1l_1\omega q}} e\lr{\pm\frac{\overline{q}(d_1l_1x-d_2l_2)e_2n_2}{d_1l_1\omega}}. \notag
\end{align}
For the first factor, we have the trivial bound.
\begin{align} \label{eqn:contributionoffirstfactor}
    \sumstar_{\substack{x\mod{\eta c}\\ (u_2\overline{x}-u_1,\eta c)=\eta}} |\mathcal{A}(x)|^2 \ll \sumstar_{\substack{x\mod{\eta c}\\ (u_2\overline{x}-u_1,\eta c)=\eta}} \Bigg(q^{\epsilon} \frac{u_2c}{N_1} \cdot \frac{E_1^{\ell+\frac{k}{2}}}{u_2c} \Bigg)^2 \leq c^{1+\epsilon}\cdot \Bigg(q^{\epsilon} \cdot \frac{E_1^{\ell+\frac{k}{2}}}{N_1} \Bigg)^2.
\end{align}
To analyze the second factor, we use the following lemma.
\begin{lem} \label{lem:largesieve}
    Let $\mathcal{B}_{\nu}(x;\omega)$ be defined as in $(\ref{eqn:secondfactor})$ with $\mathrm{Re}(\nu) \ll \frac{1}{\log q}$ and $(\omega,q )=1$. Then
    \begin{align*}
        \sumstar_{x\mod{\omega}} |\mathcal{B}_{\nu}(x;\omega)|^2 \ll \omega^{1+\epsilon} (E_2N_2)^{2\ell+k-1+\epsilon}+ (E_2N_2)^{2\ell+k+\epsilon}.
    \end{align*}
\end{lem}
\begin{proof}
    Since $(\omega,q)=1$, we have the additive reciprocity
    \begin{align*}
        \frac{\overline{a}}{b}+ \frac{\overline{b}}{a} \equiv \frac{1}{ab} \mod{1},
    \end{align*}
    where $(a,b)=1$, $\overline{a}$ is the inverse of $a \mod{b}$, and $\overline{b}$ is the inverse of $b\mod{a}$. Then we write
    \begin{align*}
        e\lr{\pm\frac{d_2l_2e_2n_2}{{d_1l_1\omega q}}} = e\lr{\pm\frac{\overline{\omega}d_2l_2e_2n_2}{d_1l_1 q}}  e\lr{\pm\frac{\overline{q}d_2l_2e_2n_2}{d_1l_1\omega }}
    \end{align*}
    and simplify $\mathcal{B}_{\nu}(x;\omega)$ as
    \begin{align*}
     \sum_{e_2} \mu(d_2e_2)\mu^2(d_2l_2e_2) e_2^{\ell+\frac{k}{2}-1}  \psi(d_2l_2^2e_2) F\lr{\frac{e_2}{E_2}}  \sum_{n_2} n_2^{\ell+\frac{k}{2}-1+\nu} F\lr{\frac{n_2}{N_2}}e\lr{\pm\frac{\overline{\omega}d_2l_2e_2n_2}{d_1l_1 q}} e\lr{\frac{\overline{qx}e_2n_2}{\omega}}.
    \end{align*}
    Glue the variables $e_2$ and $n_2$ together, we denote
    \begin{align*}
        a_n := n^{\ell+\frac{k}{2}-1+\nu} e\lr{\pm\frac{\overline{\omega}d_2l_2n}{d_1l_1 q}} \sum_{d\mid n} \frac{1}{d^{\nu}} \mu(d_2 d) \mu^2(d_2l_2d) \psi(d_2l_2^2 d) F\lr{\frac{d}{E_2}} F\lr{\frac{n/d}{N_2}}\quad\text{and}\quad n\asymp E_2N_2. 
    \end{align*}
    After applying the additive Large Sieve inequality, we obtain the desired result. 
    \begin{align*}
       \sumstar_{x\mod{\omega}} |\mathcal{B}_{\nu}(x;\omega)|^2 = \sumstar_{x\mod{\omega}} \Bigg|\sum_{n} a_n e\lr{\frac{\overline{qx}n}{\omega}}\Bigg|^2
     \leq  (\omega^{1+\epsilon}+ E_2N_2) (E_2N_2)^{2\ell+k-1+\epsilon}.
    \end{align*}
\end{proof}
Using $(\ref{eqn:contributionoffirstfactor})$ and Lemma \ref{lem:largesieve}, we derive that
\begin{align*} 
 \mathcal{R}_2^{\pm}(k_1\neq 0) & \ll \sum_{\ell=0}^{\infty} \frac{(2\pi)^{2\ell+k-1}}{\ell!(\ell+k-1)!} \frac{(E_1N_1)^{\ell+\frac{k}{2}}}{N_1q^{2\ell+k-\epsilon}} \sum_{\substack{d_1,d_2,l_1,l_2\\ d_1l_1^2\leq \frac{M}{E_1}, d_2l_2^2\leq \frac{M}{E_2}}} \frac{1}{d_1d_2l_1l_2} \sum_{\substack{1\leq \eta<N_1^2 \\ (\eta,q)=1}} \frac{1}{\eta^{2\ell+k}} \sum_{\substack{\frac{N_2^2}{\eta}\leq c<\frac{N_1^2}{\eta} \\ (c,q)=1}} \frac{1}{c^{2\ell+k-\frac{1}{2}}} \\
 & \times \Bigg( (\eta c)^{\frac{1}{2}+\epsilon} (E_2N_2)^{\ell+\frac{k}{2}-\frac{1}{2}+\epsilon} + (E_2N_2)^{\ell+\frac{k}{2}+\epsilon}\Bigg).
\end{align*}
Note that $\mathcal{C} = \frac{\sqrt{E_1E_2N_1N_2}}{q}\leq N_2^2 \iff \frac{\sqrt{E_1E_2N_1}}{q}\leq N_2^{\frac{3}{2}}$, so we can derive that
\begin{align*}
    \mathcal{R}_2^{\pm}(k_1\neq 0) \ll \frac{E_1E_2^{\frac{1}{2}}}{ q^{\frac{7}{4}-\epsilon}} +  \frac{E_1E_2}{q^{2-\epsilon}}.
\end{align*}
For $\mathcal{R}_2^{\pm}(0)$, we have $
 \theta'(y,0) \ll q^{\epsilon} \implies \frac{d_1l_1E_1N_1}{d_2l_2\eta q^{1+\epsilon}} \ll c$. After applying the Cauchy-Schwarz inequality to the sum over $x$, Lemma \ref{lem:largesieve} says that \begin{align*}
     \mathcal{R}_2^{\pm}(0) 
    & \ll \sum_{\ell=0}^{\infty} \frac{(2\pi)^{2\ell+k-1}}{\ell!(\ell+k-1)!} \frac{(E_1N_1)^{\ell+\frac{k}{2}}}{q^{2\ell+k-\epsilon}} \sum_{\substack{d_1,d_2,l_1,l_2 \\ d_1l_1^2\leq \frac{M}{E_1}, d_2l_2^2\leq \frac{M}{E_2}}} \frac{1}{d_1d_2l_1l_2u_2} \sum_{\substack{1\leq \eta <N_1^2\\ (\eta,q)=1}} \frac{1}{\eta^{2\ell+k}} \sum_{\substack{\mathcal{L}_1\leq c<\frac{N_1^2}{\eta} \\ (c,q)=1}} \frac{1}{c^{2\ell+k+1}} \\
    & \times \Bigg(\eta^{\frac{1}{2}+\epsilon} c^{1+\epsilon} (E_2N_2)^{\ell+\frac{k}{2}-\frac{1}{2}+\epsilon} +c^{\frac{1}{2}} (E_2N_2)^{\ell+\frac{k}{2}+\epsilon}\Bigg)
\end{align*}
with $\mathcal{L}_1 = \max\Big\{\frac{N_2^2}{\eta}, \frac{d_1l_1E_1N_1}{d_2l_2\eta q^{1+\epsilon}} \Big\}$. If we suppose $\mathcal{L}_1 = \frac{N_2^2}{\eta}\implies E_1N_1 \leq \frac{d_2l_2q^{1+\epsilon}}{d_1l_1}N_2^2$, then the second factor is
\begin{align*}
    & \ll \sum_{\ell=0}^{\infty} \frac{(2\pi)^{2\ell+k-1}}{\ell!(\ell+k-1)!} \frac{(E_1E_2N_1N_2)^{\ell+\frac{k}{2}}}{q^{2\ell+k-\epsilon}} \sum_{\substack{d_1,d_2,l_1,l_2 \\ d_1l_1^2\leq \frac{M}{E_1}, d_2l_2^2\leq \frac{M}{E_2}}} \frac{1}{d_1d_2l_1l_2u_2} \sum_{\substack{1\leq \eta <N_1^2 \\ (\eta,q)=1}} \frac{1}{\eta^{2\ell+k}} \sum_{\substack{\frac{N_2^2}{\eta}\leq c < \frac{N_1^2}{\eta}\\ (c,q)=1}} \frac{1}{c^{2\ell+k+\frac{1}{2}}} \\
    & \ll \sum_{\ell=0}^{\infty} \frac{(2\pi)^{2\ell+k-1}}{\ell!(\ell+k-1)!} \frac{M^{\ell+\frac{k}{2}}}{q^{\ell+\frac{k}{2}-\epsilon}},
\end{align*}
for $k\geq 5$. Now supposing $\mathcal{L}_1 = \frac{d_1l_1E_1N_1}{d_2l_2\eta q^{1+\epsilon}}$, a similar computation will give us the same result. Using the same argument, we can also derive the contribution from the first factor is
\begin{align*}
    \ll \sum_{\ell=0}^{\infty} \frac{(2\pi)^{2\ell+k-1}}{\ell!(\ell+k-1)!} \frac{M^{\ell+\frac{k}{2}}}{E_2^{\frac{1}{2}} q^{\ell+\frac{k}{2}-\epsilon}}.
\end{align*}

Finally, we have the following lemma to analyze $\mathcal{R}_3^{\pm}$.
\begin{lem} \label{lem:noPoissonSummation}
With the notation above, we have
    \begin{align*}
        \mathcal{R}_3^{\pm} \ll \sum_{\ell=0}^{\infty} \frac{(2\pi)^{2\ell+k-1}}{\ell!(\ell+k-1)!} \Bigg( \frac{(E_1E_2)^{\ell+\frac{k}{2}-\frac{1}{2}}}{q^{2\ell+k-\epsilon}} + \frac{E_1^{\ell+\frac{k}{2}} E_2^{\ell+\frac{k}{2}-\frac{1}{2}}}{q^{2\ell+k-\epsilon}} + \frac{E_1^{\ell+\frac{k}{2}-\frac{1}{2}} E_2^{\ell+\frac{k}{2}}}{q^{2\ell+k-\epsilon}} + \frac{(E_1E_2)^{\ell+\frac{k}{2}}}{q^{2\ell+k-\epsilon}} \Bigg).
    \end{align*}
\end{lem}
\begin{proof}
By $(\ref{eqn:V})$ and $(\ref{eqn:Besselsmall})$, we have
\begin{align*}
    \mathcal{R}_3^{\pm} & = 2i^{-k-1} \sum_{\ell=0}^{\infty} \frac{(-1)^{\ell}(2\pi)^{2\ell+k-1}}{\ell!(\ell+k-1)!} \frac{1}{q^{2\ell+k}} \sum_{d_1,d_2,l_1,l_2} \frac{1}{d_1d_2l_1l_2} \sum_{N_1^2\leq c} \frac{1}{c^{2\ell+k}} \int_{|t|\leq q^{\epsilon}} \lr{\frac{q}{4\pi^2d_1d_2}}^{\sigma+it} \\
    & \times \frac{\Gamma^2(\sigma+it)}{\Gamma^2(\frac{k}{2})} \frac{G^2(\sigma+it)}{\sigma+it} \sumstar_{x\mod{c}} \mathcal{B}_{-\sigma-it}(x;c) \mathcal{C}_{-\sigma-it}(x;c) \; dt + O(q^{-A}),
\end{align*}
where $\mathcal{B}_{\nu}(x;c)$ is defined as in $(\ref{eqn:secondfactor})$ and $\mathcal{C}_{\nu}(x;c)$ is defined similarly as
\begin{align*}
    \mathcal{C}_{\nu}(x;\omega):= \sum_{e_1} \mu(d_1e_1)\mu^2(d_1l_1e_1) & e_1^{\ell+\frac{k}{2}-1}  \psi(d_1l_1^2e_1) F\lr{\frac{e_1}{E_1}}  \\
    & \times \sum_{n_1} n_1^{\ell+\frac{k}{2}-1+\nu} F\lr{\frac{n_1}{N_1}} e\lr{\pm\frac{d_1l_1e_1n_1}{d_2l_2\omega q}} e\lr{\pm\frac{\overline{q}(d_2l_2x-d_1l_1)e_1n_1}{d_2l_2\omega}}.
\end{align*}
Apply the Cauchy-Schwarz inequality to the sum over $x$, then Lemma \ref{lem:largesieve} says that
\begin{align*}
    & \mathcal{R}_3^{\pm}  \ll  \sum_{\ell=0}^{\infty} \frac{(2\pi)^{2\ell+k-1}}{\ell!(\ell+k-1)!} \frac{1}{q^{2\ell+k-\epsilon}} \sum_{\substack{d_1,d_2,l_1,l_2 \\ d_1l_1^2\leq \frac{M}{E_1}, d_2l_2^2\leq \frac{M}{E_2}}} \frac{1}{d_1d_2l_1l_2} \sum_{\substack{N_1^2\leq c \\ (c,q)=1}} \frac{1}{c^{2\ell+k}} \Bigg( c^{1+\epsilon} (E_1E_2N_1N_2)^{\ell+\frac{k}{2}-\frac{1}{2}+\epsilon} \\
    & +  c^{\frac{1}{2}+\epsilon} (E_1N_1)^{\ell+\frac{k}{2}+\epsilon} (E_2N_2)^{\ell+\frac{k}{2}-\frac{1}{2}+\epsilon} + c^{\frac{1}{2}+\epsilon} (E_1N_1)^{\ell+\frac{k}{2}-\frac{1}{2}+\epsilon} (E_2N_2)^{\ell+\frac{k}{2}+\epsilon} + (E_1E_2N_1N_2)^{\ell+\frac{k}{2}+\epsilon} \Bigg) \\
    & \ll \sum_{\ell=0}^{\infty} \frac{(2\pi)^{2\ell+k-1}}{\ell!(\ell+k-1)!} \Bigg( \frac{(E_1E_2)^{\ell+\frac{k}{2}-\frac{1}{2}}}{q^{2\ell+k-\epsilon}} + \frac{E_1^{\ell+\frac{k}{2}} E_2^{\ell+\frac{k}{2}-\frac{1}{2}}}{q^{2\ell+k-\epsilon}} + \frac{E_1^{\ell+\frac{k}{2}-\frac{1}{2}} E_2^{\ell+\frac{k}{2}}}{q^{2\ell+k-\epsilon}} + \frac{(E_1E_2)^{\ell+\frac{k}{2}}}{q^{2\ell+k-\epsilon}} \Bigg),
\end{align*}
where we have used the assumptions that $N_2\leq N_1$ and $k\geq 5$.
\end{proof}
Now summing over $\sumd_{E_1,E_2,N_1,N_2}$, we obtain that
\begin{align} \label{eqn:Csmall}
    \sumd_{\substack{E_1,E_2,N_1,N_2 \\ 1\leq E_1, E_2\leq M \\ \mathcal{C} \leq N_2^2}} \mathcal{Q}_{c>\mathcal{C}}^*(E_1,E_2,N_1,N_2) =  \sumd_{\substack{E_1,E_2,N_1,N_2 \\ 1\leq E_1, E_2\leq M \\ \mathcal{C} \leq N_2^2}} \mathcal{R}_1^{\pm}(0,0) + O (Mq^{-1+\epsilon}).
\end{align}

\subsubsection{$\mathcal{C}>N_2^2$} In this case, we split the sum over $c$ in two ranges.
\begin{align*}
& \mathcal{Q}_{c>\mathcal{C}}^*(E_1,E_2,N_1,N_2) =  \frac{4\pi}{q} \sum_{d_1,l_1,e_1} \sum_{d_2,l_2,e_2} \frac{\mu(d_1e_1)\mu(d_2e_2)\mu^2(d_1l_1e_1) \mu^2(d_2l_2e_2)  }{d_1d_2l_1l_2\sqrt{e_1e_2} }  \psi(d_1l_1^2e_1) \psi(d_2l_2^2e_2)   \\
& \times F\lr{\frac{e_1}{E_1}}F\lr{\frac{e_2}{E_2}} \Bigg\{ \sum_{ \mathcal{C} \leq c<N_1^2} \frac{1}{c} + \sum_{N_1^2\leq c} \frac{1}{c} \Bigg\} \sumstar_{\substack{x\mod{c} }} \Bigg\{ \mathcal{H}_q^{+} + \mathcal{H}_q^- \Bigg\} =: \mathcal{R}_1^{\pm} + \mathcal{R}_2^{\pm}.
\end{align*}
For $\mathcal{R}_2^{\pm}$, we can just apply Lemma \ref{lem:noPoissonSummation}. Now for $\mathcal{R}_1^{\pm}$, we apply Poisson summation to the sum over $n_1$.
\begin{align*}
    & \mathcal{R}_1^{\pm} = \frac{4\pi i^{\mp k}}{q} \sum_{d_1,l_1,e_1} \sum_{d_2,l_2,e_2} \frac{\mu(d_1e_1)\mu(d_2e_2)\mu^2(d_1l_1e_1)\mu^2(d_2l_2e_2)}{d_1d_2l_1l_2\sqrt{e_1e_2}}\psi(d_1l_1^2e_1)\psi(d_2l_2^2e_2)F\lr{\frac{e_1}{E_1}} F\lr{\frac{e_2}{E_2}} \\
    & \times N_1^{\frac{1}{2}} \sum_{\substack{1\leq \eta <N_1^2 \\ (\eta,q)=1}} \frac{1}{\eta} \sum_{\substack{\frac{\mathcal{C}}{\eta}\leq c<\frac{N_1^2}{\eta} \\ (c,q)=1}} \frac{1}{c} \sumstar_{\substack{x\mod{\eta c}\\ (u_2\overline{x}-u_1,\eta c)=\eta}} \sum_{k_1} \delta(e_1\equiv \mp\alpha\mod{u_2c}) \\
    & \times \sum_{n_2} \frac{1}{\sqrt{n_2}} F\lr{\frac{n_2}{N_2}} e\lr{\pm\frac{d_2l_2e_2n_2}{d_1l_1\eta cq}} e\lr{\pm\frac{\overline{q}(d_1l_1x- d_2l_2)e_2n_2}{d_1l_1\eta c}} \Bigg\{ \mathcal{I}^{\pm}(0) + \mathcal{I}^{\pm}(k_1\neq 0) \Bigg\} + O(q^{-A}) \\
    & =: \mathcal{R}_1^{\pm}(0) + \mathcal{R}_1^{\pm}(k_1\neq 0) + O(q^{-A}),
\end{align*}
where $\mathcal{I}^{\pm}(k_1)$ is defined as in $(\ref{eqn:I})$. After applying the Cauchy-Schwarz inequality to the sum over $x$, Lemma \ref{lem:largesieve} says that
    \begin{align*}
        \mathcal{R}_1^{\pm}(k_1\neq 0)
       & \ll \sum_{\ell=0}^{\infty} \frac{(2\pi)^{2\ell+k+1}}{\ell!(\ell+k-1)!} \frac{(E_1N_1)^{\ell+\frac{k}{2}}}{N_1q^{2\ell+k-\epsilon}} \sum_{\substack{d_1,d_2,l_1,l_2 \\ d_1l_1^2\leq \frac{M}{E_1}, d_2l_2^2\leq \frac{M}{E_2}}} \frac{1}{d_1d_2l_1l_2} \sum_{\substack{1\leq \eta < N_1^2 \\ (\eta,q)=1}} \frac{1}{\eta^{2\ell+k}} \sum_{\substack{\frac{\mathcal{C}}{\eta}\leq c < \frac{N_1^2}{\eta} \\ (c,q)=1 }} \frac{1}{c^{2\ell+k-\frac{1}{2}}} \\
       & \times \Bigg( (\eta c)^{\frac{1}{2}+\epsilon}(E_2N_2)^{\ell+\frac{k}{2}-\frac{1}{2}+\epsilon} + (E_2N_2)^{\ell+\frac{k}{2}+\epsilon} \Bigg).
\end{align*}
Recall that $N_2^2 \leq \mathcal{C} = \frac{\sqrt{E_1E_2N_1N_2}}{q} \iff N_2^{\frac{3}{2}} \leq \frac{\sqrt{E_1E_2N_1}}{q}$, so we can derive that
\begin{align*}
    \mathcal{R}_1^{\pm}(k_1\neq 0) \ll \frac{E_1E_2^{\frac{1}{2}}}{ q^{\frac{7}{4}-\epsilon}} +  \frac{E_1E_2}{q^{2-\epsilon}}.
\end{align*}
For $\mathcal{R}_{1}^{\pm}(0)$, we have
\begin{align*}
    \mathcal{R}_1^{\pm}(0) &\ll  \sum_{\ell=0}^{\infty} \frac{(2\pi)^{2\ell+k-1}}{\ell!(\ell+k-1)!} \frac{(E_1N_1)^{\ell+\frac{k}{2}}}{q^{2\ell+k-\epsilon}} \sum_{\substack{d_1,d_2,l_1,l_2\\ d_1l_1^2\leq \frac{M}{E_1}, d_2l_2^2\leq \frac{M}{E_2}}} \frac{1}{d_1d_2l_1l_2u_2} \sum_{\substack{1\leq \eta<N_1^2 \\ (\eta,q)=1}} \frac{1}{\eta^{2\ell+k}} \sum_{\substack{\mathcal{L}_0 \leq c<\frac{N_1^2}{\eta} \\ (c,q)=1}} \frac{1}{c^{2\ell+k+1}} \\
    & \times \Bigg ((\eta c)^{\frac{1}{2}+\epsilon}(E_2N_2)^{\ell+\frac{k}{2}-\frac{1}{2}+\epsilon} + c^{\frac{1}{2}+\epsilon} (E_2N_2)^{\ell+\frac{k}{2}+\epsilon} \Bigg)
\end{align*}
with $\mathcal{L}_0 = \max\Big\{\frac{\mathcal{C}}{\eta}, \frac{d_1l_1E_1N_1}{d_2l_2\eta q^{1+\epsilon}} \Big\}$. If we suppose $\mathcal{L}_0 = \frac{\mathcal{C}}{\eta}$, then 
\begin{align*}
    \mathcal{R}_1^{\pm}(0) \ll \frac{M^{\frac{5}{2}}}{ E_2^{\frac{1}{2}} q^{\frac{5}{2}-\epsilon}} +  \frac{M}{q^{1-\epsilon}}.
\end{align*}
If $\mathcal{L}_0 = \frac{d_1l_1E_1N_1}{d_2l_2\eta q^{1+\epsilon}}$, then we have
\begin{align*}
    \mathcal{R}_1^{\pm}(0) \ll \frac{M^{\frac{3}{2}} E_1^{\frac{1}{3}}}{q^{\frac{11}{6}-\epsilon}} + \frac{M}{q^{1-\epsilon}}.
\end{align*}
After summing over $\sumd_{E_1,E_2,N_1,N_2}$, we obtain that
\begin{align} \label{eqn:Clarge}
    \sumd_{\substack{E_1,E_2,N_1,N_2 \\ 1\leq E_1, E_2\leq M \\ N_2^2< \mathcal{C}}} \mathcal{Q}_{c>\mathcal{C}}^*(E_1,E_2,N_1,N_2) \ll Mq^{-1+\epsilon}. 
\end{align}
Now combining $(\ref{eqn:Csmall})$ and $(\ref{eqn:Clarge})$, we derive that
\begin{align} \label{eqn:cLarge}
 \sumd_{\substack{E_1,E_2,N_1,N_2 \\ 1\leq E_1, E_2\leq M \\ 1\leq N_1N_2\leq q}} \mathcal{Q}_{c>\mathcal{C}}^*(E_1,E_2,N_1,N_2) = \sumd_{\substack{E_1,E_2,N_1,N_2 \\ 1\leq E_1, E_2\leq M \\ 1\leq N_1N_2\leq q}}  \mathcal{R}_{1}^{\pm}(0,0) + O\lr{Mq^{-1+\epsilon}}.
\end{align}

\subsection{$\mathcal{Q}_{c\leq \mathcal{C}}^*(E_1,E_2,N_1,N_2)$}
Let $\mathcal{H}_q^{\pm}$ be defined as in $(\ref{eqn:originalsums})$ and we apply Poisson summation to the sums over $n_1$ and $n_2$.
\begin{align*}
     \sum_{c \leq \mathcal{C}} \frac{1}{c} \sumstar_{x\mod{c}} \mathcal{H}_q^{\pm} & = i^{\mp k} (N_1N_2)^{\frac{1}{2}} \sum_{1\leq \eta<\mathcal{C}} \frac{1}{\eta} \sum_{c< \frac{\mathcal{C}}{\eta}} \frac{1}{c} \sumstar_{\substack{x\mod{\eta c}\\ (u_2\overline{x}-u_1,\eta c)=\eta}} \sum_{k_1} \sum_{k_2} \delta\lr{e_1\equiv\mp \alpha \mod{u_2c}} \\ 
    & \times \delta\lr{e_2\equiv \mp \beta \mod{u_1c}}  \mathcal{I}^{\pm}(k_1,k_2).
 \end{align*}
Followed by a similar argument in the proof of Corollary \ref{cor:BesselSum}, we then use ($\ref{eqn:Bessellarge}$) for the Bessel function and write
\begin{align*}
& \mathcal{I}^{\pm}(k_1,k_2) = \frac{(\eta cq)^{\frac{1}{2}}}{i\sqrt{2} \pi^2 (e_1e_2N_1N_2)^{\frac{1}{4}}} \int_{|t|\leq q^{\epsilon}} \lr{\frac{q}{4\pi^2d_1d_2N_1N_2}}^{\sigma+it} \frac{\Gamma^2(\frac{k}{2}+\sigma+it)}{\Gamma^2(\frac{k}{2})} \frac{G^2(\sigma+it)}{\sigma+it}  \\
& \times \iint_{\mathbb{R}^2} y^{-\frac{3}{4}-\sigma-it} z^{-\frac{3}{4}-\sigma-it} F(y)F(z) \Bigg\{ W\lr{\frac{4\pi\sqrt{e_1e_2N_1N_2yz}}{cq}} e\lr{\frac{2\pi\sqrt{e_1e_2N_1N_2yz}}{cq}- \frac{k}{4}+\frac{1}{8}} \\
& + \overline{W}\lr{\frac{4\pi\sqrt{e_1e_2N_1N_2yz}}{cq}} e\lr{-\frac{2\pi\sqrt{e_1e_2N_1N_2yz}}{cq}+ \frac{k}{4}-\frac{1}{8}}\Bigg\} e\lr{\pm\frac{d_1l_1e_1N_1y}{d_2l_2cq}} e\lr{\pm\frac{d_2l_2e_2N_2z}{d_1l_1cq}}  \\
& \times e\lr{-\frac{k_1N_1y}{u_2c}} e\lr{-\frac{ k_2N_2z}{u_1c}} \; dydz dt + O(q^{-A})=: \mathcal{I}^{\pm}(k_1,k_2,W) + \mathcal{I}^{\pm}(k_1,k_2, \overline{W}) + O(q^{-A}).
\end{align*}
By symmetry, it is sufficient to analyze
\begin{align*}
& \mathcal{I}^{\pm}(k_1,k_2,W) = \frac{(\eta cq)^{\frac{1}{2}}}{i\sqrt{2} \pi^2 (e_1e_2N_1N_2)^{\frac{1}{4}}} \int_{|t|\leq q^{\epsilon}} \lr{\frac{q}{4\pi^2d_1d_2N_1N_2}}^{\sigma+it} \frac{\Gamma^2(\frac{k}{2}+\sigma+it)}{\Gamma^2(\frac{k}{2})} \frac{G^2(\sigma+it)}{\sigma+it}  \\
& \times \iint_{\mathbb{R}^2} y^{-\frac{3}{4}-\sigma} z^{-\frac{3}{4}-\sigma} F(y)F(z) W\lr{\frac{4\pi\sqrt{e_1e_2N_1N_2yz}}{cq}} e\lr{-\frac{k}{4}+\frac{1}{8}} e(\theta(y,z,k_1,k_2)) \; dydz dt,
\end{align*}
with the phase function
\begin{align*}
    \theta(y,z,k_1,k_2) = -\frac{t\log y}{2\pi} \pm \frac{d_1l_1e_1N_1y}{d_2l_2\eta cq} -\frac{k_1N_1y}{u_2c} - \frac{t\log z}{2\pi} \pm \frac{d_2l_2e_2N_2z}{d_1l_1\eta cq} - \frac{k_2N_2z}{u_1c} + \frac{2\sqrt{e_1e_2N_1N_2yz}}{\eta cq}.
\end{align*}
Note that we have
\begin{align*}
\frac{\partial \theta(y,z,k_1,k_2)}{\partial y} &  = -\frac{t}{2\pi y} \pm B - \frac{k_1N_1}{u_2c} + \frac{A_1}{\sqrt{y}}, \\
\frac{\partial \theta(y,z,k_1,k_2)}{\partial z} &  = -\frac{t}{2\pi z} \pm D - \frac{k_2N_2}{u_1c} + \frac{A_2}{\sqrt{z}},
\end{align*}
where $A_1 = \frac{\sqrt{e_1e_2N_1N_2z}}{\eta cq}$ and $A_2 =\frac{\sqrt{e_1e_2N_1N_2y}}{\eta cq}$. 

We claim that the main terms of $\mathcal{Q}_{c\leq \mathcal{C}}^*(E_1,E_2,N_1,N_2)$ are the zero harmonics $k_1=k_2=0$. To justify this, we first suppose $d_1l_1\sqrt{E_1N_1} \gg q^{\epsilon} d_2l_2\sqrt{E_2N_2}\iff u_1\sqrt{E_1N_1}\gg q^{\epsilon}u_2\sqrt{E_2N_2}$, then
\begin{align*}
    \Big| \pm B + \frac{\sqrt{e_1e_2N_1N_2z}}{\eta cq\sqrt{y}} \Big| \asymp B.
\end{align*}
We divide into two cases to consider.

\noindent Case $1$: $|-\frac{t}{2\pi y}\pm B|\asymp t$. In this case, we consider only the terms where 
\begin{align*}
    \frac{k_1N_1}{u_2c} \asymp t \implies k_1 \ll q^{\epsilon} u_2\sqrt{E_2N_2} \cdot \frac{\sqrt{E_1N_1}}{N_1q} \implies k_1 \ll \frac{M}{q},
\end{align*}
where we have used the fact that $u_1E_1\leq d_1l_1^2E_1\leq M$.

\noindent Case $2$: $|-\frac{t}{2\pi y}\pm B|\asymp B$. In this case, we consider only the terms where
\begin{align*}
    \frac{k_1N_1}{u_2c} \asymp B \implies k_1 \asymp \frac{u_1E_1}{\eta q} \ll \frac{M}{q}.
\end{align*}
For $M<q$, both cases say that the main term is the zero harmonic $k_1=0$. 
\begin{align*}
    \frac{\partial \theta(y,z,k_1,k_2)}{\partial y}\Big\vert_{k_1=0}  = -\frac{t}{2\pi y} \pm B + \frac{A_1}{\sqrt{y}}.
\end{align*}
Recall that $\eta c\leq \mathcal{C} = \frac{\sqrt{E_1E_2N_1N_2}}{q}$, we can derive a lower bound for the partial derivative.
\begin{align*}
    \Big| -\frac{t}{2\pi y} \pm B +\frac{A_1}{\sqrt{y}} \Big| \gg \frac{u_1E_1N_1}{u_2q}\cdot \frac{q}{\sqrt{E_1E_2N_1N_2}}  \gg q^{\epsilon}.
\end{align*}
Thus, integrating by parts many times can show that the contribution from $\mathcal{I}^{\pm}(k_1,k_2,W)$ is negligible. Similar argument can be applied to the case when $d_2l_2\sqrt{E_2N_2} \gg q^{\epsilon} d_1l_1\sqrt{E_1N_1}$. So we can assume that $d_1l_1\sqrt{E_1N_1}\asymp d_2l_2\sqrt{E_2N_2}$, which means the double zero harmonics $k_1=k_2=0$ are the main terms of $\mathcal{Q}_{c\leq\mathcal{C}}^*(E_1,E_2,N_1,N_2)$. Combining this observation with (\ref{eqn:qdividesc}) and (\ref{eqn:cLarge}), we can extend the sum over $c$ to all positive integers to get that
\begin{align*}
    & \mathcal{Q}_{\mathrm{error}}(E_1,E_2,N_1,N_2) := \frac{4\pi}{q}
     \sum_{d_1,d_2,l_1,l_2} \frac{1}{d_1d_2l_1l_2} \sum_{c=1}^{\infty} \frac{1}{c} \sum_{e_1\equiv 0\mod{u_2c}} \frac{\mu(d_1e_1)\mu^2(d_1 l_1 e_1)} {\sqrt{e_1}}\psi(d_1l_1^2e_1) F\lr{\frac{e_1}{E_1}} \\
     & \times  \sum_{e_2\equiv 0\mod{u_1c}} \frac{\mu(d_2e_2)\mu^2(d_2l_2e_2)}{\sqrt{e_2}} \psi(d_2l_2^2e_2) F\lr{\frac{e_2}{N_2}} \iint_{\mathbb{R}^2} y^{-\frac{1}{2}} z^{-\frac{1}{2}} F\lr{\frac{y}{N_1}} F\lr{\frac{z}{N_2}} V\lr{\frac{4\pi^2d_1d_2yz}{q}} \\
    & \times \sum_{\eta= 1}^{\infty} \frac{1}{\eta} J_{k-1}\lr{\frac{4\pi\sqrt{e_1e_2yz}}{c\eta q}} \mathcal{K}\Bigg\{e\lr{\frac{d_1l_1e_1y}{d_2l_2c\eta q}}e\lr{\frac{d_2l_2e_2z}{d_1l_1c\eta q}}\Bigg\} \; dydz \sumstar_{\substack{x\mod{c\eta} \\ (u_2\overline{x}-u_1,c\eta)=\eta}} 1 + O\lr{Mq^{-1+\epsilon}},
\end{align*}
where $\mathcal{K}$ is defined as in $(\ref{eqn:OperatorKappa})$.
By using M\"obius inversion to sieve out the coprime condition under the sum over $x$, we then do a change of variable and apply Lemma \ref{lem:CRT}.
\begin{align*}
    & \mathcal{Q}_{\mathrm{error}}(E_1,E_2,N_1,N_2) \\
    & = \frac{4\pi}{q} \sum_{d_1,d_2,l_1,l_2} \frac{1}{d_1d_2l_1l_2} \sum_{(b,u_1u_2)=1} \frac{\mu(b)}{b} \sum_{c=1}^{\infty} \sum_{e_1\equiv 0\mod{u_2bc}} \frac{\mu(d_1e_1)\mu^2(d_1 l_1 e_1)}{\sqrt{e_1}}\psi(d_1l_1^2e_1) F\lr{\frac{e_1}{E_1}} \\
    & \times  \sum_{e_2\equiv 0\mod{u_1bc}} \frac{\mu(d_2e_2)\mu^2(d_2l_2e_2)}{\sqrt{e_2}} \psi(d_2l_2^2e_2) F\lr{\frac{e_2}{E_2}} \iint_{\mathbb{R}^2} y^{-\frac{1}{2}} z^{-\frac{1}{2}} F\lr{\frac{y}{N_1}} F\lr{\frac{z}{N_2}}V\lr{\frac{4\pi^2 d_1d_2yz}{q}} \\
    & \times \sum_{\eta= 1}^{\infty} \frac{1}{\eta} J_{k-1}\lr{\frac{4\pi\sqrt{e_1e_2yz}}{bc\eta q}} \mathcal{K}\Bigg\{e\lr{\frac{d_1l_1e_1y}{d_2l_2bc\eta q}}e\lr{\frac{d_2l_2e_2z}{d_1l_1bc\eta q}}\Bigg\} \prod_{\substack{p\mid c \\ p\nmid b\eta}} \lr{1-\frac{1}{p}} \sum_{h\mid (\eta,u_1u_2)} \mu(h) \; dydz + O\lr{\frac{M}{q^{1-\epsilon}}}.
\end{align*}
For the sum over $\eta$, we further write
\begin{align} \label{eqn:etaSumTransform}
    & \sum_{\eta= 1}^{\infty} \frac{1}{\eta} J_{k-1}\lr{\frac{4\pi\sqrt{e_1e_2yz}}{bc\eta q}} \mathcal{K}\Bigg\{e\lr{\frac{d_1l_1e_1y}{d_2l_2bc\eta q}}e\lr{\frac{d_2l_2e_2z}{d_1l_1bc\eta q}}\Bigg\} \prod_{\substack{p\mid c \\ p\nmid b\eta}} \lr{1-\frac{1}{p}} \sum_{h\mid (\eta,u_1u_2)} \mu(h) \\ \notag
    = & \sum_{h\mid u_1u_2} \frac{\mu(h)}{h} \sum_{\eta= 1}^{\infty} \frac{1}{\eta} J_{k-1}\lr{\frac{4\pi\sqrt{e_1e_2yz}}{bch\eta q}} \mathcal{K}\Bigg\{e\lr{\frac{d_1l_1e_1y}{d_2l_2bch\eta q}}e\lr{\frac{d_2l_2e_2z}{d_1l_1bch\eta q}}\Bigg\} \prod_{\substack{p\mid c \\ p\nmid bh\eta}} \lr{1-\frac{1}{p}} \\ \notag 
    = & \sum_{h\mid u_1u_2} \frac{\mu(h)}{h} \sum_{\gamma\mid c} \prod_{\substack{p\mid c\\ p\nmid bh\gamma}} \lr{1-\frac{1}{p}} \sum_{\eta= 1}^{\infty} \frac{1}{\eta} J_{k-1}\lr{\frac{4\pi\sqrt{e_1e_2yz}}{bch\eta q}} \mathcal{K}\Bigg\{e\lr{\frac{d_1l_1e_1y}{d_2l_2bch\eta q}}e\lr{\frac{d_2l_2e_2z}{d_1l_1bch\eta q}}\Bigg\} \sum_{g\mid (\frac{c}{\gamma}, \frac{\eta}{\gamma})} \mu(g) \\ \notag 
    = & \sum_{h\mid u_1u_2} \frac{\mu(h)}{h} \sum_{\gamma\mid c} \frac{1}{\gamma} \prod_{\substack{p\mid c\\ p\nmid bh\gamma}} \lr{1-\frac{1}{p}} \sum_{g\mid \frac{c}{\gamma}} \frac{\mu(g)}{g} T\Bigg(y,z,\frac{d_1l_1e_1}{d_2l_2bch\gamma gq}, \frac{d_2l_2e_2}{d_1l_1bch\gamma gq}\Bigg) \notag,
\end{align}
where $T(y,z,\alpha,\beta)$ is defined as in $(\ref{eqn:etaSum})$. Summing over $\sumd_{E_1,E_2,N_1,N_2}$, we get that
\begin{align*}
    \mathcal{Q}_{\text{error}}(\psi) & = \frac{4\pi}{q} \sum_{d_1,d_2,l_1,l_2} \frac{1}{d_1d_2l_1l_2} \sum_{(b,u_1u_2)=1} \frac{\mu(b)}{b} \sum_{c=1}^{\infty} \sum_{e_1\equiv 0\mod{u_2bc}} \frac{\mu(d_1e_1)\mu^2(d_1 l_1 e_1)}{\sqrt{e_1}}\psi(d_1l_1^2 e_1) \\
    & \times \sum_{e_2\equiv 0\mod{u_1bc}} \frac{\mu(d_2e_2)\mu^2(d_2l_2e_2)}{\sqrt{e_2}} \psi(d_2l_2^2e_2) \sum_{\substack{h\mid u_1u_2}} \frac{\mu(h)}{h} \sum_{\gamma\mid c} \frac{1}{\gamma} \prod_{\substack{p\mid c\\ p\nmid bh\gamma}} \lr{1-\frac{1}{p}} \sum_{g\mid \frac{c}{\gamma}} \frac{\mu(g)}{g} \\
    & \times T_1\lr{-\frac{1}{2},-\frac{1}{2},\frac{d_1l_1e_1}{d_2l_2bch\gamma gq}, \frac{d_2l_2e_2}{d_1l_1bch\gamma gq};d_1d_2}+ O\lr{\frac{M}{q^{1-\epsilon}}},
\end{align*}
where $T_1(a,b,\alpha,\beta;X)$ is defined as in $(\ref{eqn:BesselSum2})$. Apply Corollary \ref{cor:BesselSum}, we derive that
\begin{align*}
\mathcal{Q}_{\text{error}}(\psi) &= \frac{1}{\pi i} \sum_{l_1,l_2} \frac{1}{l_1l_2} \int_{(\epsilon)} \lr{\frac{4\pi^2}{q}}^{s} \frac{\Gamma^2(\frac{k}{2}-s)}{\Gamma^2(\frac{k}{2})}G^2(s) \zeta(1-2s) \sum_{d_1} \frac{1}{d_1^{1+s}} \sum_{d_2} \frac{1}{d_2^{1+s}} \sum_{(b,u_1u_2)=1} \frac{\mu(b)}{b^{2s}} \sum_{c=1}^{\infty} c^{1-2s} \\
& \times \sum_{h\mid u_1u_2} \frac{\mu(h)}{h^{2s}} \sum_{\gamma\mid c} \frac{1}{\gamma^{2s}} \prod_{\substack{p\mid c \\ p\nmid bh\gamma}} \lr{1-\frac{1}{p}} \sum_{g\mid \frac{c}{\gamma}} \frac{\mu(g)}{g^{2s}} \sum_{e_1\equiv 0\mod{u_2bc}} \frac{\mu(d_1e_1)\mu^2(d_1l_1e_1)}{e_1^{1-s}}\psi(d_1l_1^2e_1) \\
& \times \sum_{e_2\equiv 0\mod{u_1bc}} \frac{\mu(d_2e_2)\mu^2(d_2l_2e_2)}{e_2^{1-s}} \psi(d_2l_2^2e_2) \; \frac{ds}{s} + O\lr{\frac{M}{q^{1-\epsilon}}}.
\end{align*}
After a change of variables, we use (\ref{eqn:contourformollifier}) to further write
\begin{align*}
    \mathcal{Q}_{\text{error}}(\psi) & = \frac{1}{\pi i} \lr{\frac{1}{2\pi i}}^2 \int_{(3)} \int_{(3)} M^{t_1+t_2} \widehat{P_M}(t_1) \widehat{P_M}(t_2)  \sum_{l_1} \frac{1}{l_1^{1+2t_1}} \sum_{l_2} \frac{1}{l_2^{1+2t_2}} \int_{(\epsilon)} \lr{\frac{4\pi^2}{q}}^{s}  \frac{\Gamma^2(\frac{k}{2}-s)}{\Gamma^2(\frac{k}{2})}G^2(s) \\
    & \times \zeta(1-2s) \sum_{d_1} \frac{1}{d_1^{1+s+t_1}} \frac{1}{u_1^{1-s+t_2}} \sum_{d_2} \frac{1}{d_2^{1+s+t_2}} \frac{1}{u_2^{1-s+t_1}}\sum_{(b,u_1u_2)=1} \frac{\mu(b)}{b^{2+t_1+t_2}} \sum_{c=1}^{\infty} \frac{1}{c^{1+t_1+t_2}} \sum_{h\mid u_1u_2} \frac{\mu(h)}{h^{2s}} \\
    & \times \sum_{e_1} \frac{\mu(d_1u_2bce_1) \mu^2(d_1l_1u_2bce_1)}{e_1^{1-s+t_1}} \sum_{e_2} \frac{\mu(d_2u_1bce_2) \mu^2(d_2l_2u_1bce_2)}{e_2^{1-s+t_2}}  \sum_{\gamma\mid c} \frac{1}{\gamma^{2s}} \prod_{\substack{p\mid c \\ p\nmid bh\gamma}} \lr{1-\frac{1}{p}} \sum_{g\mid c/\gamma} \frac{\mu(g)}{g^{2s}} \\
    & \times \frac{ds}{s} \frac{dt_1}{t_1} \frac{dt_2}{t_2} + O\lr{\frac{M}{q^{1-\epsilon}}}.
\end{align*}
Recall that $u_i = \frac{d_il_i}{(d_1l_1,d_2l_2)}$. We also observe that the sums over $d_1,d_2,l_1,l_2,b,c,e_1,$ and $e_2$ are all jointly multiplicative. So we can write them in terms of an Euler product $\prod_{p} \mathcal{S}(p)$ with the generic term
\begin{align*}
    & \mathcal{S}(p) =  \sum_{d_1,d_2,l_1,l_2,b,c,e_1,e_2\geq 0} \frac{1}{p^{d_1(2+t_1+t_2)}} \frac{1}{p^{d_2(2+t_1+t_2)}} \frac{1}{p^{l_1(2-s+2t_1+t_2)}} \frac{1}{p^{l_2(2-s+t_1+2t_2)}} (p^{d_1+l_1}, p^{d_2+l_2})^{2-2s+t_1+t_2}  \\
    & \times \frac{\mu(p^b)}{p^{b(2+t_1+t_2)}} \frac{1}{p^{c(1+t_1+t_2)}} \frac{1}{p^{e_1(1-s+t_1)}} \frac{1}{p^{e_2(1-s+t_2)}} \mu\lr{\frac{p^{d_1+d_2+l_2+b+c+e_1}}{(p^{d_1+l_1},p^{d_2+l_2})}} \mu^2\lr{\frac{p^{d_1+d_2+l_1+l_2+b+c+e_1}}{(p^{d_1+l_1},p^{d_2+l_2})}}  \\
    & \times \mu\lr{\frac{p^{d_1+d_2+l_1+b+c+e_2}}{(p^{d_1+l_1},p^{d_2+l_2})}} \mu^2\lr{\frac{p^{d_1+d_2+l_1+l_2+b+c+e_2}}{(p^{d_1+l_1},p^{d_2+l_2})}} \sum_{h\mid \frac{p^{d_1+d_2+l_1+l_2}}{(p^{d_1+l_1}, p^{d_2+l_2})^2}} \frac{\mu(h)}{h^{2s}} \sum_{\gamma \mid p^c} \frac{1}{\gamma^{2s}} \prod_{\substack{q\mid p^c \\ q\nmid p^b h\gamma}} \lr{1-\frac{1}{q}} \sum_{g\mid \frac{p^c}{\gamma}} \frac{\mu(g)}{g^{2s}} \\
    & = 1 - \frac{1}{p^{1-s+t_1}} - \frac{1}{p^{1-s+t_2}} +\frac{1}{p^{1+t_1+t_2}} + \frac{1}{p^{2-2s+t_1+t_2}} - \frac{1}{p^{2-s+2t_1+t_2}}- \frac{1}{p^{2-s+t_1+2t_2}} + \frac{1}{p^{2+2t_1+2t_2}},
\end{align*}
where we have used the following lemma \cite[Lemma A.1]{CL}.
\begin{lem}  \label{lem:EulerProduct}
The contribution to the local factor at $p$ from
\begin{align*}
\sum_{\gamma\mid c} \frac{1}{\gamma^{\alpha_1-\beta_1}} \sum_{g\mid \frac{c}{\gamma}} \frac{\mu(g)}{g^{\alpha_1-\beta_1}} \prod_{\substack{p\mid c \\ p\nmid bh\gamma}} \lr{1-\frac{1}{p}}
\end{align*}
is $1$ if $p\nmid c$ or $p\mid bh$. Otherwise, it is
\begin{align*}
    1-\frac{1}{p} + \frac{1}{p^{1+\alpha_1-\beta_1}}.
\end{align*}
\end{lem}
Shifting $\mathrm{Re}(t_1) = \mathrm{Re}(t_2) = 3$ to $\mathrm{Re}(t_1) = \mathrm{Re}(t_2) = \frac{\epsilon}{3}$, then
\begin{align*}
    \mathcal{Q}_{\text{error}}(\psi) & = \frac{1}{\pi} \lr{\frac{1}{2\pi i}}^2 \int_{(\frac{\epsilon}{3})}\int_{(\frac{\epsilon}{3})} M^{t_1+t_2} \widehat{P_M}(t_1) \widehat{P_M}(t_2) \int_{(\epsilon)} \lr{\frac{4\pi^2}{q}}^{s} \frac{\Gamma^2(\frac{k}{2}-s)}{\Gamma^2(\frac{k}{2})}G^2(s) \\
    & \times \frac{\zeta(1-2s)\zeta(1+t_1+t_2)}{\zeta(1-s+t_1)\zeta(1-s+t_2)} A(s,t_1,t_2) \; \frac{ds}{s} \frac{dt_1}{t_1} \frac{dt_2}{t_2} + O\lr{\frac{M}{q^{1-\epsilon}}},
\end{align*}
where $A(s,t_1,t_2)$ is some Euler product that converges absolutely in the region of $0<\mathrm{Re}(s)<\frac{1}{2}$ and $\mathrm{Re}(t_1),\mathrm{Re}(t_2)>0$. Thus, we can conclude that
\begin{align*}
    \mathcal{Q}_{\text{error}}(\psi) \ll Mq^{-1+\epsilon}.
\end{align*}
\end{section}

{\bf Declaration of AI Use.} Throughout the preparation of this manuscript, the authors declare that no generative artificial intelligence (AI) or AI-assisted technologies were used. Moreover, the authors reviewed and edited all text and take full responsibility for the content of the publication.

\end{document}